\documentclass[a4paper,9pt,reqno]{amsart}
\usepackage[T1]{fontenc}
\usepackage[utf8]{inputenc}
\usepackage{txfonts}
\usepackage[margin=15.5mm,headsep=5mm]{geometry}
\usepackage{array,microtype}
\usepackage[hidelinks]{hyperref}
\AtBeginDocument{%
  \setlength{\jot}{2pt}%
  \setlength{\abovedisplayskip}{2.6pt plus 1pt minus 1pt}%
  \setlength{\belowdisplayskip}{2.6pt plus 1pt minus 1pt}%
  \setlength{\abovedisplayshortskip}{2pt plus 1pt}%
  \setlength{\belowdisplayshortskip}{2.6pt plus 2pt minus 1pt}}
\numberwithin{equation}{section}
\theoremstyle{plain}
\newtheorem{theorem}{Theorem}[section]
\newtheorem{lemma}[theorem]{Lemma}
\newtheorem{proposition}[theorem]{Proposition}
\newtheorem{corollary}[theorem]{Corollary}
\DeclareMathOperator{\ord}{ord}
\DeclareMathOperator{\supp}{supp}
\DeclareMathOperator{\lcm}{lcm}
\DeclareMathOperator{\aff}{aff}
\DeclareMathOperator{\cd}{cd}

\allowdisplaybreaks[1]
\hypersetup{pdfauthor={Yucen Mu, Huijuan Qi, Wenkai Yang},pdftitle={Tiny zero-sum subsequences over finite abelian groups of rank two},pdfkeywords={Finite abelian groups, Tiny zero-sum subsequences, Short zero-sum subsequences, Cross number, Inverse zero-sum problems}}

\begin{document}
\title[Tiny zero-sum subsequences in rank two]{Tiny zero-sum subsequences over\\ finite abelian groups of rank two}

\author[Y. Mu]{Yucen Mu}
\address[Y. Mu]{Center for Applied Mathematics, Tianjin University, Tianjin 300072, P.R. China}
\email{yucen4617@tju.edu.cn}

\author[H. Qi]{Huijuan Qi}
\address[H. Qi]{Research Center for Mathematics and Interdisciplinary Sciences, Shandong
University, Qingdao 266237, China, and the Frontiers Science Center for Nonlinear Expectations, Ministry of
Education, Qingdao 266237, China}
\email{huijaunqi175@163.com}

\author[W. Yang]{Wenkai Yang}
\address[W. Yang]{Center for Combinatorics, Nankai University, Tianjin 300071, P.R. China}
\email{9820250116@nankai.edu.cn}

\begin{abstract}
Let $\mathsf t(G)$ be the least integer $t$ such that every sequence of length $t$ over a finite abelian group $G$ has a nonempty zero-sum subsequence of cross number at most one.
We prove that $\mathsf t(C_m\oplus C_{km})=(k+2)m-2$ for $k=1$ and for every $k\ge7$.
We characterize the extremal sequences for $k=1$, for $k=11$ or $k\ge13$, and for $k=7$ when $m$ is a prime power or $m\in\{10,15\}$.
In these cases with $m,k\ge2$, some element of order $km$ occurs at least $\lceil(k+1)/2\rceil m-1$ times, and this bound is best possible.
Finally, $\mathsf t(C_m\oplus C_{km})/((k+2)m-2)$ tends to one uniformly as $km\to\infty$.
\end{abstract}
\maketitle
\section{Introduction and main results}
Let $G$ be a finite abelian group written additively, and let $C_n$ denote a cyclic group of order $n$.
For a sequence $S=g_1\cdot\ldots\cdot g_\ell$ over $G$ put
\[
 |S|=\ell,\qquad \sigma(S)=\sum_{i=1}^{\ell}g_i,\qquad
 \mathsf v_g(S)=|\{i:g_i=g\}|,\qquad
 \mathsf k(S)=\sum_{i=1}^{\ell}\frac1{\ord(g_i)} .
\]
A nonempty zero-sum sequence $S$ is \emph{short} if $|S|\le\exp(G)$ and \emph{tiny} if its cross number $\mathsf k(S)$ is at most one.
Let $\eta(G)$ and $\mathsf t(G)$ denote the least lengths forcing a short and a tiny zero-sum subsequence, respectively.
Since $|S|\le\exp(G)\mathsf k(S)$, we have $\eta(G)\le\mathsf t(G)$.

Lemke and Kleitman \cite[Theorem 1]{LK89} proved that $\mathsf t(C_n)=n$, settling a conjecture of Erd\H os and Lemke.
Girard \cite[Theorem 2.2]{Gi12} showed that $\mathsf t(G)$ is bounded above by a constant times $\exp(G)$ for groups of fixed rank.
For groups of rank two he proposed the following conjecture \cite[Conjecture 1]{Gi12}. For all positive integers $m$ and $k$,
\begin{equation}\label{eq:P}
 P(m,k)\colon\qquad \mathsf t(C_m\oplus C_{km})=\eta(C_m\oplus C_{km})=(k+2)m-2.
\end{equation}
The value of $\eta(C_m\oplus C_{km})$ is known (see \cite[Theorem 4.1]{Sc12}).
For a prime $p$ and $a\ge1$, Girard \cite[Section 6]{Gi12} observed that $P(p^a,1)$ holds.
Fan, Gao, Peng, Wang and Zhong \cite[Theorem 1.4]{FGPWZ13} proved $P(2,p)$, and Wang \cite[Theorem 2]{Wa20} proved $P(3,p)$ for $p\ge5$.
Gao, Hui, Li, Qin and Yin \cite[Theorems 1.4 and 1.5(b)]{GHLQY22} proved $P(m,1)$ for $\sum_{p\mid m}1/p<1$ and $P(2,p^a)$.

Schmid \cite[Corollary 3.2(1)]{Sc12} characterized the sequences of length $\eta(G)-1$ without a short zero-sum subsequence over groups of rank two.
Even when $\mathsf t(G)=\eta(G)$, the corresponding inverse problems can have different answers.
For instance, let $m,k\ge2$, $n=km$ and let $(f,e)$ be a basis of $C_m\oplus C_n$ with $\ord(f)=m$ and $\ord(e)=n$.
The nonempty zero-sum subsequences of $S=e^{n-1}(f+ke)^{m-1}(-f)^{m-1}$ are precisely
\[
 T_j=e^{n-jk}(f+ke)^j(-f)^j,\quad
 |T_j|=n-j(k-2)\le n,\quad \mathsf k(T_j)=1+j/m>1\quad (1\le j<m).
\]

For the square we show that the two inverse problems coincide. A set $B\subseteq C_n^r$ is called \emph{$n$-hollow} if the number of elements in the support of every zero-sum sequence of length $n$ over $B$ is $1$

\begin{theorem}\label{thm:square}
For every integer $n\ge2$,
\[\mathsf t(C_n^2)=\eta(C_n^2)=3n-2.\]
A sequence $S$ of length $3(n-1)$ over $C_n^2$ has no tiny zero-sum subsequence if and only if
\[S=g_1^{n-1}g_2^{n-1}g_3^{n-1},\qquad\{0,g_1,g_2,g_3\}\text{ is an }n\text{-hollow set of size four}.\]
\end{theorem}

\begin{theorem}\label{thm:direct}
Let $m,k$ be positive integers.
Then $P(m,k)$ holds whenever $k\ge7$.
It also holds when $m\le3$, when $C_m\oplus C_{km}$ is a $p$-group, or when $k=2$ and $m$ is a prime power.
\end{theorem}

For $m,k\ge2$ and $\mathbf c=(c_1,\ldots,c_{m-1})\in[1,k]^{m-1}$ put
\[
 U_j(\mathbf c)=\max_{|I|=j}\sum_{i\in I}(c_i-\gcd(c_i,k)),\qquad
 V_j(\mathbf c)=\max_{|I|=j}\sum_{i\in I}(k-c_i)\qquad(1\le j<m),
\]
where $I\subseteq[1,m-1]$. Each maximum is the sum of the $j$ largest entries of the corresponding list.

\begin{theorem}\label{thm:inverse}
Let $m,k\ge2$, $n=km$ and $G=C_m\oplus C_n$.
Let $S$ be a sequence of length $n+2m-3$ over $G$, and suppose that $\mathsf v_g(S)\ge\lfloor(n-1)/2\rfloor$ for some $g\in G$ of order $n$.
Then $S$ has no tiny zero-sum subsequence if and only if, for some basis $(f,e)$ of $G$ with $\ord(f)=m$ and $\ord(e)=n$, it has one of the following forms.
\begin{enumerate}
\item[(1)] $S=e^{jm-1}(e+f)^{(k+1-j)m-1}(-xf)^{m-1}$, where $j,x$ are integers, $2\le j\le k-1$ and $\gcd(x,m)=1$.
\item[(2)] For lists $\mathbf c,\mathbf d$ in $[1,k]^{m-1}$,
\[S=e^{n-1}\prod_{i=1}^{m-1}(f+c_ie)\prod_{i=1}^{m-1}(-xf+(d_i-yk)e),\]
where $x,y$ are integers, $\gcd(xy,m)=1$ and at least one of $x\equiv-1$, $y\equiv1$, $x\equiv y$ holds modulo $m$.
Let $a_b,r,s\in[1,m-1]$ be defined by $a_b\equiv bx$ and $ry\equiv s(x+1-y)\equiv1\pmod m$ for $1\le b<m$.
The lists satisfy
\[U_{a_r}(\mathbf c)+U_r(\mathbf d)<k,\qquad V_{a_s}(\mathbf c)+V_s(\mathbf d)<k.\]
\end{enumerate}
The multiplicity hypothesis may be omitted if $k=11$ or $k\ge13$, and also for $k=7$ when $m$ is a prime power or $m\in\{10,15\}$.
In these cases every sequence $S$ of length $n+2m-3$ without a tiny zero-sum subsequence satisfies $\mathsf v_g(S)\ge\lceil(k+1)/2\rceil m-1$ for some $g\in G$ of order $n$.
\end{theorem}

The example above belongs to (2) with $x=y=1$ and $c_i=d_i=k$.
Equality in the multiplicity bound is attained in (1) for $j=\lfloor(k+1)/2\rfloor$.
For $k=7$ we compare multiplicities in $2G$ and $3G$ to obtain the direct result.

Let $\tau(k)$ denote the number of positive divisors of $k$, $\omega(m)$ the number of distinct prime divisors of $m$, and $\log$ the natural logarithm.

\begin{theorem}\label{thm:uniform}
For positive integers $m,k$ put $\epsilon_m=1/(20\log(2+\omega(m)))$.
Then
\begin{equation}\label{eq:uniform}
0\le\mathsf t(C_m\oplus C_{km})-\eta(C_m\oplus C_{km})\le6\tau(k)m^{1-\epsilon_m}\le12(km)^{1-\epsilon_m}.
\end{equation}
In particular,
\[\lim_{N\to\infty}\ \sup_{km\ge N}\left|\frac{\mathsf t(C_m\oplus C_{km})}{\eta(C_m\oplus C_{km})}-1\right|=0.\]
\end{theorem}

After the preliminaries in Section~\ref{sec:pre}, we use $G[m]\cong C_m^2$ to extend intervals of subsequence sums (Section~\ref{sec:aux}) and $G/mG\cong C_m^2$ to construct them (Section~\ref{sec:crit}). Sections~\ref{sec:count}--\ref{sec:proofs} estimate the numbers of terms of each order. Section~\ref{sec:main} contains the proofs of the main results.

\section{Notation and preliminaries}\label{sec:pre}
All groups are finite abelian. For $a,b\in\mathbb Z$ let $[a,b]=\{i\in\mathbb Z:a\le i\le b\}$ and $a_+=\max\{a,0\}$.
For a sequence $S$ over $G$, we write $1$ for the empty sequence, $T\mid S$ for a subsequence and $ST^{-1}$ for its complement. Disjointness refers to positions. For $A\subseteq G$ and $0\le j\le |S|$ put
\[
\begin{aligned}
 S_A&=\prod_{g\in A}g^{\mathsf v_g(S)},&
 \supp(S)&=\{g\in G:\mathsf v_g(S)>0\},&
 \mathsf h(S)&=\max_{g\in G}\mathsf v_g(S),\\
 \Sigma_j(S)&=\{\sigma(T):T\mid S,\ |T|=j\},&
 \Sigma^*(S)&=\bigcup_{j=0}^{|S|}\Sigma_j(S),&
 G[a]&=\{g\in G:ag=0\}.
\end{aligned}
\]
We write $aG=\{ag:g\in G\}$. A sequence is zero-sum free if it has no nonempty zero-sum subsequence. In sums and products over divisors, $p$ denotes a prime. For $b\ge1$ put $\nu_p(b)=\max\{i:p^i\mid b\}$, $b_{p'}=b/p^{\nu_p(b)}$ and $\Omega(b)=\sum_{p\mid b}\nu_p(b)$. We write $\mathbf1_A$ for the indicator of a condition $A$.

The constants $\mathsf D(G)$ and $\mathsf s(G)$ are the least lengths forcing a nonempty zero-sum subsequence and a zero-sum subsequence of length $\exp(G)$, respectively.
For $G=C_m\oplus C_n$, $m\mid n$, we use \cite[Theorem 4.1]{Sc12}
\begin{equation}\label{eq:DES}
 \mathsf D(G)=m+n-1,\qquad \eta(G)=2m+n-2,\qquad \mathsf s(G)=2m+2n-3 .
\end{equation}
By Savchev and Chen \cite[Theorem 8]{SC07}, if $S$ is zero-sum free over $C_b$ and $|S|=\ell>b/2$, then $S=\prod_{i=1}^\ell(a_i e)$ for a generator $e$ of $C_b$ and positive integers $a_i$ with $\sum_i a_i<b$.

For $n\ge2$, Property C \cite[Corollary 3.2(1)]{Sc12} gives the following characterization. A sequence $S$ of length $3(n-1)$ over $C_n^2$ has no short zero-sum subsequence if and only if
\[
 S=g_1^{n-1}g_2^{n-1}g_3^{n-1},\qquad B=\{0,g_1,g_2,g_3\}\text{ is an }n\text{-hollow set of size four}.
\]
Indeed, deleting or adjoining zeros relates nonconstant zero-sum sequences of length $n$ over $B$ to short zero-sum subsequences of $S$. In particular, $\ord(g_i)=n$ for $i=1,2,3$.

Let $n=\exp(G)$. A positive integer $w$ is an admissible label for $g$ if $w\mid n$ and $g\in G[n/w]$, equivalently $w\mid w_g=n/\ord(g)$ (cf.\ \cite[Definition 2.1]{Qi26}). The weight $\mathsf w(U)$ is the sum of the labels in $U$. Unless otherwise specified, we use the labels $w_g$, so that $\mathsf w(U)=n\mathsf k(U)$.

\begin{lemma}\label{lem:compress}
Let $G$ be a finite abelian group of exponent $n$ and let $S$ be an admissibly labelled sequence over $G$ with no nonempty zero-sum subsequence of weight at most $n$.
For pairwise disjoint nonempty $U_i\mid S$ and $w_i\mid n$ satisfying
\[
 \mathsf w(U_i)\le w_i,\qquad \sigma(U_i)\in G[n/w_i]\qquad(1\le i\le r),
\]
replace each $U_i$ by its sum with label $w_i$. The resulting sequence has the same property and, in particular, has no tiny zero-sum subsequence.
\end{lemma}
\begin{proof}
Expanding the sums preserves the sum and does not increase the weight \cite[Lemma 3.1]{GHLQY22}. The last assertion follows from $\mathsf w(U)\le n\mathsf k(U)$.
\end{proof}

Throughout, for $n=km$ put
\[
 G=C_m\oplus C_n,\qquad K=mG\cong C_k,\qquad \bar g=g+K\in G/K\cong C_m^2.
\]
For $g\in G$ set $c_g=\gcd(k,w_g)$ and $d_g=m/\gcd(m,\ord(g))$. Writing $\ord(g)=(m/d_g)b$ gives $b\mid k$, $\gcd(b,d_g)=1$ and
\begin{equation}\label{eq:wdc}
 w_g=d_gc_g,\qquad c_g=k/b,\qquad g\in d_gC_m\oplus d_gc_gC_n,\qquad \ord(\bar g)\mid m/d_g.
\end{equation}

\section{Auxiliary lemmas}\label{sec:aux}

The next proof adapts the completion argument of \cite[Lemmas 3.1 and 3.2]{Qi26}.

\begin{lemma}\label{lem:completion}
Let $n\ge2$, and let $S$ be an admissibly labelled sequence over $C_n^2$ without a nonempty zero-sum subsequence of weight at most $n$.
Suppose that three distinct nonzero elements $g_1,g_2,g_3$ occur with label one exactly $h_i=n-1-\delta_i$ times, where $\delta_i\ge0$ and $\Delta=\sum_i\delta_i<n/2$.
Then $B=\{0,g_1,g_2,g_3\}$ is $n$-hollow.
If $|S|=3(n-1)-b$ and $E$ is the number of all other terms of $S$, then $E\le b$.
\end{lemma}
\begin{proof}
Put $g_0=0$, $\delta_0=0$, $h_0=n-1$ and adjoin $g_0^{h_0}$ with label one. The resulting sequence has no zero-sum subsequence of weight $n$. Call $C=\prod_{i=0}^3g_i^{h_i}$ the core and the remaining terms exceptional.

Fix $i$. Let $E_j$ be disjoint subsequences of exceptional terms, possibly empty, and $A_j$ arbitrary sequences over $B\setminus\{g_i\}$ with labels one. We claim that
\[
 v_j=\mathsf w(E_jA_j)\in[1,\delta_i],\quad \sigma(E_jA_j)=v_jg_i\qquad\text{imply}\qquad\sum_jv_j\le\delta_i .
\]
Otherwise, for the first $r$ with $u=\sum_{j\le r}v_j>\delta_i$,
\[
 u\le2\delta_i\le\min_{l\ne i}h_l,\qquad n-u\le h_i,\qquad
 g_i^{n-u}\prod_{j\le r}E_jA_j
 \ \text{is a zero-sum subsequence of weight }n .
\]
In particular $E_j=1$ is impossible by repetition. A nonconstant zero-sum sequence of length $n$ over $B$ would use some $g_i$ more than $h_i$ times, leaving such an $A_j$. Thus $B$ is $n$-hollow.

For $1<m\mid n$ write $\bar g$ for reduction modulo $m$. Repetition $n/m$ times shows that $\bar B$ is $m$-hollow of size four, since coincident images with multiplicities $1,m-1$ would also lift to a nonconstant zero-sum sequence. For $x\in C_m^2$, every zero-sum subsequence of length $m$ of $(-x)\prod_{i=0}^3\bar g_i^{m-1}$ uses the distinguished term $-x$. Hence by \eqref{eq:DES},
\[
 \Sigma_{m-1}\Bigl(\prod_{i=0}^3\bar g_i^{m-1}\Bigr)=C_m^2 .
\]
For each exceptional term $z=Dx$ of label $D<n$ take $m=n/D$ and $A$ of length $m-1$ over $B$ with $\sigma(\bar A)=-\bar x$. Then $\sigma(zA^D)=0$ and $\mathsf w(zA^D)=n$. Some $g_i$ occurs in $A^D$ more than $h_i$ times. Removing its copies from $A^D$ leaves a sequence as in the claim, of weight $v\ge2$ since $z$ is exceptional. Summing over $i$ gives $2E\le\sum v\le\Delta=E+b$.
\end{proof}

Let $n=pa$ with $p$ prime and $G=C_n^2$. A \emph{block} of $T$ over $G$ is a nonempty $U\mid T$ with $|U|\le p$ and value $\sigma(U)\in pG$. Put $|T|=3(n-1)-w$ and $\ell=3(a-1)-\lfloor w/p\rfloor$. Every family of at most $\ell$ disjoint blocks extends to $\ell$ since
\[
 |T|-p(\ell-1)=4p-3-(w\bmod p)\ge\eta(C_p^2).
\]
To pass between two such families of size $\ell$, insert each missing block of the second, deleting the intersecting blocks or, if none, one block outside the second family. Extend to $\ell$ after each insertion. At most $p$ values change per step. Thus if in every family, possibly with fixed terms adjoined, three multiplicities exceed $b+p$ and all others are at most $b$, the same three values occur with multiplicity greater than $b+p$ throughout.

\begin{lemma}\label{lem:classes}
Let $p$ be a prime, $a>p$, $n=pa$ and $G=C_n^2$.
Let $T$ be a sequence over $G$ without a short zero-sum subsequence, and let $A\subseteq pG$ with $|A|=3$ such that $\{0\}\cup A$ is $a$-hollow of size four.
Suppose that every block of $T$ has its value in $A$ and that the terms of $T$ lie in at most $c$ cosets of $pG$.
If $|T|-(p+1)c>2(n-p)$, then precisely three cosets of $pG$ contain at least $p+2$ terms of $T$.
In each of these cosets all but at most one term of $T$ are equal.
\end{lemma}
\begin{proof}
In a coset containing at least $p+2$ terms, two disjoint unequal pairs, together with $p-2$ fixed terms, would give four block values in $A$ by choosing one term per pair. Adjacent values differ and opposite sums agree, so $2x=y+z$ for $x,y,z\in A$, $x\ne y,z$. Adding $a-2$ copies of $x$ contradicts hollowness. Thus all but at most one term coincide.

In each such coset take a maximal family of blocks $g^p$ of its most frequent term $g$. At most $p+1$ terms per coset remain. The number of blocks exceeds $2(a-1)$, and no value occurs $a$ times. Hence there are three such cosets with distinct values $pg_1,pg_2,pg_3$. For any block $U$ of most frequent terms put $y=\sigma(U)$. Since
\[
 \sum_{g\mid U}pg+(a-p)y=0,\qquad |U|+a-p\le a,
\]
hollowness gives $|U|=p$ and $pg=y$ for every $g\mid U$. For a fourth coset with most frequent term $g$, the sequence $g\prod_{i=1}^3g_i^{p-1}$ has a block by \eqref{eq:DES}. It must be $gg_i^{p-1}$, whence $g-g_i\in pG$, a contradiction.
\end{proof}

\begin{lemma}\label{lem:lift}
Let $D$ be a positive divisor of $N$ with $A_0=N/D\ge143$, and suppose that every prime divisor of $D$ is smaller than two distinct prime divisors of $A_0$.
If $D>1$, suppose also that its least prime divisor $p_*$ satisfies $4p_*^2\le A_0$.
If $T$ is a sequence over $C_N^2$ without a short zero-sum subsequence and $|T|=3(N-1)-w$ with $0\le w<D$, then all but at most $w$ terms of $T$ are equal to one of three distinct elements.
Together with zero these elements form an $N$-hollow set.
\end{lemma}
\begin{proof}
We use induction on $\Omega(D)$, starting with Property C at $D=1$.
Let $D>1$, let $p$ be the largest prime divisor of $D$, and let $n=N$, $a=n/p$ and $b=\lfloor w/p\rfloor<D/p$.
The values of any $\ell=3(a-1)-b$ disjoint blocks have no short zero-sum subsequence in $pG$, by expansion.
By the induction hypothesis for $(a,D/p)$, three values have multiplicity at least $a-1-2b$, they form an $a$-hollow set with zero, and there are at most $b$ other values.

We have $a-1-2b>b+p$ and $4w+2(p+1)p^2+6<n$.
Indeed, $w<n/A_0$ and $b<a/A_0$.
For $p=2$ we use $a\ge143$.
For $p\ge3$ we use $a\ge2A_0\ge2(p+2)(p+4)$ if $D>p$, and $a\ge4p^2$ and $w<p$ if $D=p$.
By the exchange argument the three values are the same for all families.
We remove from $T$ a maximal family of disjoint blocks with other values.
It has at most $b$ members, since it extends to $\ell$ blocks, so the remaining sequence $T'$ satisfies $|T'|\ge3(n-1)-2w$ and $|T'|-(p+1)p^2>2(n-p)$.
By Lemma~\ref{lem:classes} there are three elements $g_i$ with $\sum_i(n-1-\mathsf v_{g_i}(T))\le2w+(p+1)p^2+3<n/2$.
The assertion follows from Lemma~\ref{lem:completion}, applied to $T$ with all labels one.
\end{proof}

We shall use Theorem~\ref{thm:square}, whose proof in Section~\ref{sec:main} uses only Section~\ref{sec:pre} and the preceding lemmas.
Let $m\ge2$, $k\ge1$, $n=km$, $G=C_m\oplus C_n$, and let $e\in G$ have order $n$.
A sequence $V$ over $G$ \emph{realizes} $[0,v]$ along $e$ if $|V|\le v$ and for every $j\in[0,v]$ there exists $V_j\mid V$, nonempty for $j>0$, such that $\sigma(V_j)=je$ and $\mathsf w(V_j)\le j$.
Let $P$ be a nonempty sequence disjoint from $V$ with $\sigma(P)=be$ and $\mathsf w(P)\le b\le v+1$.
Then $VP$ realizes $[0,v+b]$, since $[0,v]\cup[b,b+v]=[0,v+b]$.

For $g\in G$ let $b_g=\gcd(m,\ord(g))$.
Since $G/\langle e\rangle$ has order $m$, we have $b_gg\in\langle e\rangle$, and $(n/b_g)b_gg=0$.
Thus $b_gg=b_gt_ge$ for a unique $t_g\in[1,n/b_g]$.
Let $g'=g-t_ge\in G[b_g]$.
Comparing orders gives $\gcd(t_g,n/b_g)=w_g$.

\begin{lemma}\label{lem:extend}
Let $m\ge2$, $k\ge1$, $n=km$ and $G=C_m\oplus C_n$, and fix $e\in G$ of order $n$.
\begin{enumerate}
\item[(1)] Every sequence of length $2m-1$ over $G$ has a nonempty subsequence $T$ with $|T|\le m$, $\sum_{g\mid T}1/b_g\le1$, $\sigma(T)=Be$ and $\mathsf w(T)\le B\le n$.
\item[(2)] Let $S$ be a sequence over $G$ without a tiny zero-sum subsequence and with $|S|\ge n+2m-3$.
If $V\mid S$ realizes $[0,v]$ with $v\ge\lfloor(n-1)/2\rfloor$, then $v<n$, $|V|=v$, $|S|=n+2m-3$, and $B=|T|$ for every nonempty $T\mid SV^{-1}$ with $\sigma(T)=Be$ and $\mathsf w(T)\le B\le n$.
\end{enumerate}
\end{lemma}
\begin{proof}
(1) For $|R|=2m-1$ apply Theorem~\ref{thm:square} to $D(R)=(-ke)^{m-1}\prod_{g\mid R}g'$ over $G[m]\cong C_m^2$. Since $\ord(-ke)=m$, a tiny zero-sum subsequence $(-ke)^j\prod_{g\mid T}g'$ has $T\ne1$ and
\[
 \sigma(T)=Be,\qquad \mathsf w(T)\le B=jk+\sum_{g\mid T}t_g
 \le n\Bigl(\frac jm+\sum_{g\mid T}\frac1{b_g}\Bigr)
 \le n\Bigl(\frac jm+\sum_{g\mid T}\frac1{\ord(g')}\Bigr)\le n .
\]
(2) Clearly $v<n$. Starting with any prescribed $T$ if given, remove $T_i$ as in (1) from $SV^{-1}$ until at most $2m-2$ terms remain. No $B_i$ or partial sum lies in $[n-v,n]$ by completion with $V$. The first partial sum reaching $n-v$ would be at most $2(n-v-1)\le n$. Thus
\[
 n-v-1\ge\sum_iB_i\ge\sum_i|T_i|\ge|S|-|V|-(2m-2)\ge n-v-1 .\qedhere
\]
\end{proof}

\begin{lemma}\label{lem:initial}
Let $H$ be a subgroup of order $c$ of a finite abelian group $G$, let $A$ be a sequence of length at least $c$ over a coset of $H$, and let $e$ be a term of $A$ with $\mathsf v_e(A)=\mathsf h(A)$.
For every $\ell\in[1,|A|-c+1]$ there exists $V_0\mid A$ such that
\[\ell\le|V_0|\le\max\{\ell,2\ell-2\},\qquad ie\in\Sigma_i(V_0)\quad(0\le i\le|V_0|).\]
\end{lemma}
\begin{proof}
We start with $V_0=e^{v}$ for $v=\min\{\ell,\mathsf v_e(A)\}$.
While $v=|V_0|<\ell$, at least $c$ terms of $A$ remain, and we subtract $e$ from each of $c$ of them.
By the result recalled in \cite[Theorem 1]{ZY23}, the resulting sequence over $H$ has a nonempty zero-sum subsequence of length $b$ at most its maximum multiplicity.
Thus $b\le\mathsf v_e(A)\le v$, and the original $b$ terms have sum $be$.
Adjoining them to $V_0$ we obtain the indices $[0,v]\cup[b,b+v]=[0,b+v]$.
If the start is not sufficient, then the last step yields $|V_0|\le2(\ell-1)$.
\end{proof}

\begin{corollary}\label{cor:stability}
Let $G=C_m\oplus C_n$ with $m\mid n$, and let $S$ be a sequence of length $\eta(G)-1$ without a short zero-sum subsequence.
If we remove $j\le\lfloor n/2\rfloor$ terms of $S$ and adjoin any $j+1$ terms, the resulting sequence has a tiny zero-sum subsequence.
\end{corollary}
\begin{proof}
The cyclic and square cases are clear.
Otherwise \cite[Corollary 3.2(1)]{Sc12} yields either $n-1-j$ terms equal to one element of order $n$, or at least $n+m-2-j$ terms equal to one of two elements $g_1,g_2$ of order $n$ with $mg_1=mg_2$.
In the second case we keep the more frequent element, which occurs at least $m-1$ times, and combine the terms equal to the other one in groups of $m$ terms.
In both cases we realize an interval $[0,v]$ with $v\ge n-1-j\ge\lfloor(n-1)/2\rfloor$, and Lemma~\ref{lem:extend}(2) applies.
\end{proof}

Let $m,k\ge2$, $n=km$, and let $S$ be a sequence over $G=C_m\oplus C_n$. We consider products $V=V_0T_1\cdot\ldots\cdot T_j\mid S$ and $e\in G$ of order $n$ such that $V_0$ consists of terms of weight one, $ie\in\Sigma_i(V_0)$ for $0\le i\le|V_0|$, and
\begin{equation}\label{eq:product}
|V|\ge\lfloor(n-1)/2\rfloor,\quad m-1\le|V_0|\le\lfloor n/2\rfloor,\quad 1\le|T_i|=\mathsf w(T_i)\le m,\quad\sigma(T_i)=|T_i|e.
\end{equation}
The $T_i$ extend the interval in any order.
In particular, $V=V_0=e^{\lfloor(n-1)/2\rfloor}$ satisfies \eqref{eq:product}.

\begin{lemma}\label{lem:equality}
Let $m,k\ge2$, $n=km$ and $G=C_m\oplus C_n$.
Let $S$ be a sequence over $G$ of length $n+2m-3$ without a tiny zero-sum subsequence, and suppose that $S$ contains a product as in \eqref{eq:product}.
Then $m\mid\ord(g)$ for every $g\mid S$.
For a suitable $e$ of order $n$ there exist a factorization $S=WU$ with $|W|=n-1$ and a basis $(u,v)$ of $G[m]$ such that
\[\prod_{g\mid U}(g-t_ge)=u^{m-1}v^{m-1}.\]
Any two of $-ke,u,v$ form a basis of $G[m]$, and the difference of some two of them is a multiple of the third.
Either $W=e^{n-1}$ or, after interchanging $u,v$ if necessary,
\[W=e^{(k-q)m-1}(e+u)^{qm},\quad 1\le q\le k-2,\qquad (e+u)^{m-1}\mid U.\]
\end{lemma}
\begin{proof}
Choose \eqref{eq:product} with $V=e^{n-1}$ and $V_0=e^{m-1}$ if possible, and otherwise with $V_0$ constant if possible, allowing $e$ to vary.
By Lemma~\ref{lem:extend}, extend $V$ until at most $2m-2$ terms remain. Each added $T$ satisfies $|T|=\mathsf w(T)=B\le m$. Thus
\[
 S=WU,\qquad |W|=n-1,\qquad |U|=2m-2,\qquad W\text{ realizes }[0,n-1].
\]
A tiny zero-sum subsequence of $D(U)=(-ke)^{m-1}\prod_{g\mid U}g'$ would yield $T\mid U$ as in Lemma~\ref{lem:extend}(1), completed by $W$ to a tiny zero-sum subsequence of $S$. Hence Theorem~\ref{thm:square} gives
\[
 D(U)=(-ke)^{m-1}u^{m-1}v^{m-1},\qquad
 m=\ord(g')\mid b_g\mid\ord(g)\quad(g\mid U).
\]
By \cite[Corollary 3.2(1)]{Sc12} the three elements $-ke,u,v$ are, in some order, $a,b,b-xa$ for a basis $(a,b)$ and $\gcd(x,m)=1$.

Suppose $W\ne e^{n-1}$. If all terms had order $n$, then $S$ would have no short zero-sum subsequence. By \cite[Corollary 3.2(1)]{Sc12} some element would occur $n-1$ times, since the alternative includes a term of order $m$. Thus we may take $g_0\mid U$ with $\ord(g_0)<n$ and $g_0'=v$.

Fix $x\mid T_i$. Since $WT_i^{-1}$ realizes $[0,n-1-|T_i|]$ and $n-1-|T_i|\ge\lfloor(n-1)/2\rfloor$, applying Theorem~\ref{thm:square} to $D(U)x'$ and Lemma~\ref{lem:extend}(2) gives $x\mid T\mid Ux$ with
\[
 |T|=jk+\sum_{g\mid T}t_g\ge jk+|T|,\qquad j=0,\quad t_g=1\quad(g\mid T).
\]
This holds after any exchange in $U$ preserving $g'$. Since $t_{g_0}>1$, no $g\mid Tx^{-1}$ has $g'=v$. Hence $x=e-bu$ with $0\le b<m$.
Let $b>0$.
Then $T$ contains a term $g\mid U$ with $g'=u$, so every such term equals $e+u$ and $(e+u)^{m-1}\mid U$.
The sequence $(T_ix^{-1})(e+u)^{m-b}$ is disjoint from $WT_i^{-1}$, and it has sum $B'e$ and weight $B'=|T_i|-1+m-b<n$.
If $B'>|T_i|$, then $WT_i^{-1}$ completes it to a tiny zero-sum subsequence of $S$, a contradiction.
Hence $b=m-1$ and $x=e+u$.

Write $WV_0^{-1}=e^a(e+u)^b$, where $a+b\ge\lfloor(n-1)/2\rfloor$. If $b=0$, then $e^a$ gives a constant initial sequence in \eqref{eq:product}. If $b>0$, then $\ord(e+u)=n$ and $(e+u)^{m-1}\mid U$. Since $m(e+u)=me$, we may use
\[
 (e+u)^{m-1}(e+u)^b(e^m)^{\lfloor a/m\rfloor},\qquad
 m-1+b+m\lfloor a/m\rfloor\ge a+b .
\]
By our choice $V_0=e^{|V_0|}$. Now $\sigma(W)=(n-1)e$ gives $bu=0$, so $b=qm$ with $q\ge1$. Equality $q=k-1$ would give $(e+u)^{n-1}\mid S$, contrary to our choice.
\end{proof}

\begin{corollary}\label{cor:large}
Let $m,k\ge2$, $n=km$, and let $S$ over $C_m\oplus C_n$ satisfy the hypotheses of Lemma~\ref{lem:equality}. Then
\[
 m\mid\ord(g)\ (g\mid S),\qquad
 \max_{\ord(g)=n}\mathsf v_g(S)\ge \lceil(k+1)/2\rceil m-1,\qquad
 \mathsf v_g(S)\equiv-1\pmod m\ \text{if }\mathsf v_g(S)>2m-2.
\]
If $S$ has more than $m-1$ terms of order less than $n$, some element of order $n$ occurs $n-1$ times.
\end{corollary}
\begin{proof}
In Lemma~\ref{lem:equality}, $e\nmid U$ since $e'=0$. If $W\ne e^{n-1}$, then $(e+u)'=u$, so
\[
 \bigl(\mathsf v_e(S),\mathsf v_{e+u}(S)\bigr)
 =\bigl((k-q)m-1,(q+1)m-1\bigr).
\]
Both elements have order $n$ and only $m-1$ other terms remain.
\end{proof}

\section{An interval criterion}\label{sec:crit}
Let $m,k\ge2$ and $n=km$. For $s\mid m$ define
\begin{equation}\label{eq:step}
 v_0=1,\quad v_{i+1}=v_i+\min\{s,\lceil\sqrt{\min\{v_i,ms-v_i\}}\,\rceil\},\quad
 h_s=\min\{i:v_i=ms\},\quad t_s=\min\{i:v_i>ms-s\}.
\end{equation}
Put $\delta=\mathbf1_{2\nmid k}\lfloor(m-1)/2\rfloor$, $\Delta=(\Omega(m)-3)_+$ and
\begin{equation}\label{eq:lengths}
\begin{aligned}
 H_*&=3m+\Omega(m)+\lfloor\log_2(m^2)\rfloor+\max_{s\mid m}(h_s-s)+\max_{s\mid m}(t_s-s),\\
 L&=\max\{H_*,(\lfloor k/2\rfloor+3)m-1+\delta+\Delta\}.
\end{aligned}
\end{equation}

\begin{theorem}\label{thm:crit}
Let $m\ge2$, $k\ge7$, $n=km$ and $G=C_m\oplus C_n$, and let $S$ be a sequence over $G$ of length at least $n+2m-3$.
Suppose that $F\mid S$ has length $L$, that at least $H_*$ terms of $F$ have order $m$ modulo $mG$, and that $F$ is zero-sum free or $\mathsf k(F)\le1$.
If $S$ has no tiny zero-sum subsequence, then $|S|=n+2m-3$ and $S$ contains a product as in \eqref{eq:product}.
\end{theorem}

For $J\le G$ and $\varnothing\ne A\subseteq G$ write $d_J(A)=[G:J]-|(A+J)/J|$ for the number of $J$-cosets missing $A$.

\begin{lemma}\label{lem:cover}
Let $G$ be a finite abelian group, $H\le G$ and $r\ge1$, and let $A_1,\dots,A_r$ be nonempty subsets of $G$.
Let $S$ be a sequence over $G$ such that
\begin{equation}\label{eq:cover}
|S|-|S_{H_1}|\ge\Omega([G:H+H_1])+\sum_{i=1}^rd_{H_1}(A_i)\qquad(H_1\le G).
\end{equation}
Then $S$ has pairwise disjoint subsequences $B_1,\dots,B_r,R$ such that
\[A_i+\Sigma^*(B_i)=G\quad(1\le i\le r),\qquad H+\langle\supp(R)\rangle=G.\]
\end{lemma}
\begin{proof}
We induct lexicographically on $(|G|,|S|)$. If $H=A_1=\cdots=A_r=G$, take empty subsequences. By \eqref{eq:cover} at $\{0\}$ this includes $\supp(S)\subseteq\{0\}$.

Suppose equality holds at $\{0\}<J<G$. Apply induction in $G/J$ to the projections of $SS_J^{-1}$, $H$ and the $A_i$.
For each $J$-coset $D$ meeting $A_i$ translate $A_i\cap D$ into $J$, obtaining $A_{i,D}$.
For $I\le J$ we have
\[
 [H+J:H+I]=[J:(H\cap J)+I],\qquad
 d_I(A_i)-d_J(A_i)=([J:I]-1)d_J(A_i)+\sum_Dd_I^J(A_{i,D}),
\]
where $d_I^J$ is computed in $J$. Subtracting equality at $J$ from \eqref{eq:cover} at $I$ gives the hypothesis in $J$ for $S_J,H\cap J$ and all $A_{i,D}$ simultaneously.
For each $i$, combine the subsequences filling the cosets meeting $A_i$ with the one covering the quotient. The two generating subsequences together with $H$ generate $G$.

Otherwise $\supp(S)$ generates $G$ by strictness at every nonzero proper subgroup.
If $H<G$, take $g\mid S$ outside $H$ and enlarge $H$ to $H+\langle g\rangle$.
If $H=G$, choose $A_i\ne G$ and $g\mid S$ with $A_i+g\ne A_i$, and enlarge $A_i$ to $A_i\cup(A_i+g)$.
The right side of \eqref{eq:cover} never increases and decreases at $\{0\}$. Apply induction to $Sg^{-1}$ and adjoin $g$ to $R$ or $B_i$, respectively.
\end{proof}

\begin{lemma}\label{lem:boundary}
Let $H\le C_m^2$ have exponent $m$, let $c=|H|/m$, and let $U$ be a sequence over $H$ which generates $H$ and contains a term of order $m$.
For every nonempty subset $A$ of a coset of $H$,
\[\max_{g\mid U}|(A+g)\setminus A|\ge\min\bigl\{c,\sqrt{\min\{|A|,|H|-|A|\}}\bigr\}.\]
\end{lemma}
\begin{proof}
Translate $A$ into $H$. Write $b$ for the maximum, choose $g_0\mid U$ of order $m$, and put $Q=H/\langle g_0\rangle$, $a_x=|A\cap x|$ for $x\in Q$. Then
\[
 |\{x:0<a_x<m\}|\le|(A+g_0)\setminus A|\le b.
\]
For $\min a_x<j\le\max a_x$ put $E_j=\{x:a_x\ge j\}$.
If these sets exist, the sum of their stabilizers is proper in $Q$. Indeed, in order of increasing inclusion each $E_j$ contains a coset of the sum of all stabilizers considered so far.
Choose $g\mid U$ whose image $y$ lies outside this sum. Then
\[
 b\ge|(A+g)\setminus A|\ge\sum_{x\in Q}(a_{x-y}-a_x)_+
 =\sum_j|(E_j+y)\setminus E_j|\ge\max a_x-\min a_x.
\]
The last bound holds also for constant $a_x$. If $b<c=|Q|$, some $a_x$ equals $0$ or $m$, and both cannot occur as $b<m$. Thus either $A$ or $H\setminus A$ meets at most $b$ cosets in at most $b$ points each.
\end{proof}

Write $\mathcal S(B)=\Sigma^*(\bar B)$ for $B\mid F$. We retain the positions when reducing modulo $K$.

\begin{lemma}\label{lem:four}
Let $m\ge2$, $k\ge2$ and $G=C_m\oplus C_{km}$, and let $F$ be a sequence over $G$ with at least $H_*$ terms of order $m$ modulo $K=mG$.
There exist a subgroup $H\le C_m^2$ of exponent $m$ and $T\mid F$ over its preimage $\widetilde H$ such that, for $c=|H|/m$,
\[|F|-|T|\le3(m-c)+(\Omega(m/c)-1)_+.\]
Moreover, there are pairwise disjoint $B_1,B_2,B_3,B_4\mid T$ with $\langle\supp(\bar B_4)\rangle=H$ and
\[\mathcal S(B_i)=\mathcal S(B_ig^{-1}B_3)=H\qquad(i=1,2,\ g\mid B_i).\]
\end{lemma}
\begin{proof}
Put $c(J)=|J|/m$ for $J\le C_m^2$ of exponent $m$. For the available sequence $U$ over $H_0$ require
\begin{equation}\label{eq:avail}
|U|-|U_{H'}|\ge r(c(H_0)-c(H'))+\Omega([H_0:H'])\qquad(H'<H_0,\ \exp(H')=m).
\end{equation}
Start with $(H_0,U,r)=(C_m^2,\bar F,3)$. Whenever \eqref{eq:avail} fails, replace $(H_0,U)$ by $(H',U_{H'})$. The resulting pair $(H,\bar T)$ satisfies the asserted bound on $|F|-|T|$ by summing the strict inequalities.

Construct $B_3,B_1,B_2$ in this order with $r=3,2,1$, respectively. Before choosing a term, whenever equality holds in \eqref{eq:avail}, reserve $UU_{H'}^{-1}$ and replace $(H_0,U)$ by $(H',U_{H'})$. Subtraction preserves \eqref{eq:avail} inside $H'$. For $H'\le J\le H_0$,
\[
 c(H_0)-c(J)=c(J)([H_0:J]-1)\ge[H_0:J]-1 .
\]
Thus Lemma~\ref{lem:cover} in $H_0/H'$ with trivial subgroup and $r$ copies of $\{0\}$ gives disjoint coverings for the unfinished steps and a generating sequence for $B_4$, all from the reserved terms. Under strict inequality any term may be taken.
Let $H_i$ be the subgroup after step $i$ and $c_i=c(H_i)$. The terms reserved for the $i$th step cover $H/H_i$ by successive lifting.

For $B_3$ start with $P=1$ and adjoin available terms $g$ with $\bar g\notin\mathcal S(P)-\mathcal S(P)$ until none remains. Each choice doubles the sumset, so $2^{|P|}=|\mathcal S(P)|\le m^2$.
In steps two and three start anew with $W=1$ and $s=c_1,c_2$, respectively. Set
\[
 \lambda=s/c(H_0),\qquad v=\lambda|A|,\qquad |A|=\max_x|\mathcal S(W)\cap(x+H_0)|,
\]
where $A$ is a maximizing intersection translated into $H_0$. Initially $v=1$. Shrinking $H_0$ cannot decrease $v$ by averaging. By Lemma~\ref{lem:boundary} some available term adjoined to $W$ increases $v$ by at least
$\min\{s,\sqrt{\lambda\min\{v,ms-v\}}\}$.
Since $\lambda\ge1$ and the recurrence in \eqref{eq:step} is nondecreasing in $v_i$, we have the following stopping rules.
\[
\begin{array}{c|c|c|c}
 &\text{stop at}&\text{length bound}&\text{conclusion}\\ \hline
 B_1&v=ms&|W|\le h_{c_1}&A=H_2\\
 B_2&v>ms-s&|W|\le t_{c_2}&|H_3\setminus A|\le c_3-1
\end{array}
\]
Thus the reserved terms complete $B_1$.

For unfinished steps put $c_i=c(H_0)$. At any time the number discarded or reserved is at most
\[
 3(m-c)+3(c-c_1)+2(c_1-c_2)+c_2-c_3+\Omega(m/c_3)
 =3m-c_1-c_2-c_3+\Omega(m/c_3).
\]
The three steps use at most $\lfloor\log_2(m^2)\rfloor+h_{c_1}+t_{c_2}$ additional terms. Hence \eqref{eq:lengths} leaves at least $c_3+\Omega(c_3)$ terms of order $m$ in $U$. Thus $\langle\supp(U)\rangle$ has exponent $m$ and equals $H_0$ by \eqref{eq:avail}, justifying each use of Lemma~\ref{lem:boundary}.

Choose $g\mid U$ of order $m$ in $H_3$ for $B_4$. Apply Lemma~\ref{lem:cover} to $U'=Ug^{-1}$, $\langle g\rangle$ and $A$ in $H_3$. Indeed, for $J\le H_3$,
\[
 |U'|-|U'_J|\ge
 \begin{cases}
 \Omega([H_3:J])-\mathbf1_{g\notin J}&\exp(J)=m,\\
 c_3-1+\Omega(c_3)&\exp(J)<m
 \end{cases}
 \ \ge d_J(A)+\Omega([H_3:J+\langle g\rangle]).
\]
In the first case use \eqref{eq:avail} and $|J|\ge m>|H_3\setminus A|$. In the second use the remaining terms of order $m$ and $[H_3:J+\langle g\rangle]\mid c_3$. This completes a coset of $H_3$ and provides generators of $H_3$ together with $g$. The reserved terms complete $B_2,B_4$.

For $g\mid B_i$, $i=1,2$, reserved in step one, the later terms of $B_i$ cover $H_1$ and $B_3$ covers $H/H_1$. Otherwise $g$ was available at the end of step one, so $\bar g=x-y$ with $x,y\in\mathcal S(P)$. For $A'=\mathcal S(B_ig^{-1})$,
\[
 \mathcal S(B_ig^{-1}B_3)\supseteq(A'+y)\cup(A'+x)=\mathcal S(B_i)+y=H.\qedhere
\]
\end{proof}

Let $F$ be a zero-sum free sequence over $G$ and let $z$ be a generator of $K$.
Put $a(1)=0$. For $1\ne U\mid F$ with $\sigma(U)\in K$ define $a(U)\in[1,k-1]$ by $\sigma(U)=a(U)z$.
Such a nonempty sequence $U$ is called a \emph{block} if $|U|\le m$.
A list of positive integers is \emph{complete} if every integer from zero to its sum is a sum of some of its entries.

\begin{lemma}\label{lem:coef}
Let $m\ge2$, $k\ge7$, $G=C_m\oplus C_{km}$ and $K=mG$, and let $F$ be a zero-sum free sequence of length $L$ over $G$.
There is a generator $z$ of $K$ with the following properties.
\begin{enumerate}
\item[(1)] For any $s$ disjoint blocks the sum $b$ of their coefficients satisfies $b<k$ and $b-s\le\lceil k/2\rceil-3$.
\item[(2)] If one further disjoint nonempty sequence of length at most $2m$ with sum in $K$ is adjoined, then the total remains less than $k$.
If the total is $k-1$, then the resulting list is complete.
\item[(3)] For $U\mid F$ with $\sigma(U)\in K$ and $|U|\le4m$,
\begin{equation}\label{eq:coef}
-1<a(U)-|U|/m\le k/2-1,\qquad a(U)\le k/2\quad(|U|\le2m).
\end{equation}
\end{enumerate}
\end{lemma}
\begin{proof}
Put $r=\lfloor k/2\rfloor+1$, $q=k-1-r=\lceil k/2\rceil-2$. For $D\mid F$ call a disjoint family of blocks in $FD^{-1}$ \emph{$D$-full} if it leaves at most $3m-3$ terms there, and \emph{full} if $D=1$.
Every family in $FD^{-1}$ extends to a $D$-full one by $\eta(C_m^2)=3m-2$. For $s$ blocks in such an extension,
\[
 sm\ge L-|D|-3m+3\ge(r-1)m+\delta+2-|D|,\qquad
 s\ge r-j\quad (|D|\le jm+\delta).
\]

For an incomplete list of $s$ positive integers let $b$ be its sum and $i<s$ the length of its longest complete initial segment in increasing order. The next entry is at least $i+2$, so
$b\ge i+(s-i)(i+2)=2s+i(s-i-1)$.
Thus excess $b-s<s$ ensures completeness. If $s\ge r-1$, $b<k$ and the incomplete list contains one, then $2s\le b\le k-1\le2r-2$ forces
\begin{equation}\label{eq:incomplete}
 k=2r-1,\qquad s=r-1,\qquad (1,\ldots,1,r)\quad (r-2\text{ ones}).
\end{equation}
For disjoint sequences with sums in $K$ and complete coefficient list of sum $b<k$, any further disjoint nonempty $U$ with sum in $K$ satisfies $b+a(U)<k$. Otherwise a subsum $k-a(U)$ gives a zero-sum subsequence.
In \eqref{eq:incomplete} the only missing subsum in $[0,k-1]$ is $r-1$, so $a(U)=r$. Two such sequences are impossible as $3r+(r-2)=2k$. Thus at most $3m-2$ terms remain, by $\eta(C_m^2)$ followed by $\mathsf D(C_m^2)$.

A full family has $s\ge r>k/2$ zero-sum free sums in $K$. Fix $z$ giving $b<k$ by \cite[Theorem 8]{SC07}.
Every full family with $b<k$ has $b-s\le q-1$. Indeed, only $s=r$ needs proof. Then $b<2s$, and $L-rm\ge2m-1$ unused terms yield a further sequence with sum in $K$, whence $b\le k-2$.
Any $r-2$ or more blocks of this family have excess at most $q-1<r-2$. Their list is complete and contains one. We may adjoin disjoint blocks successively, preserving $b<k$ and completeness, since \eqref{eq:incomplete} would leave $L-(r-1)m\ge3m-1$ or more terms.

Insert prescribed disjoint blocks one at a time, retaining those already inserted. To insert $P$, exclude its terms one by one. For the excluded part $D\mid P$ maintain a $D$-full family contained in a full family with sum less than $k$. Each exclusion destroys at most one of $s\ge r-1$ blocks. By the preceding paragraph we can extend the surviving $r-2$ or more blocks first to a family full for the enlarged $D$, then to a full family. At $D=P$ adjoin $P$ to the $P$-full family and extend again. This proves (1).

For $U$ as in (2) extend the given blocks to a $U$-full family. Its $s\ge r-2$ blocks have a complete list by (1), so adjoining $U$ keeps the total below $k$.
If the new list is incomplete, \eqref{eq:incomplete} gives $s=r-2$ and $a(U)=r$ since block coefficients are at most $q$.
At least $L-rm\ge2m-1$ terms remain, giving a disjoint $V$ with $|V|\le2m-1$ and $a(V)=r$. Both choices $U,V$ together with the $r-2$ blocks satisfy \eqref{eq:incomplete}. Hence
\[
 \min\{|U|,|V|\}\ge L-(r-2)m-(3m-2)\ge m+\delta+1,\qquad |UV|\ge3m
\]
since $k$ is odd. Take a block $P\mid UV$. As $\sigma(UV)=2rz=z$, the nonempty $UVP^{-1}$ together with $a(P)-1\le q-1$ of the blocks of coefficient one has sum zero. This contradiction proves completeness. If the original total with $U$ was $k-1$, no block was added, proving (2).

Let $E$ be the excess of the original blocks. For $|U|\le jm+\delta$, $j=1,2$, we have $s\ge r-j$. Equality leaves at least $2m-1$ terms, so completeness gives $s+E+a(U)\le k-1-\mathbf1_{s=r-j}$. Thus
\begin{equation}\label{eq:aU}
 a(U)\le q+1-E\quad(|U|\le2m),\qquad a(U)\le q-E\quad(|U|\le m+\delta).
\end{equation}

To prove (3), take $U\ne1$ and put $j=\lceil |U|/m\rceil$, $\epsilon=\mathbf1_{|U|\le(j-1)m+\delta}$. It suffices to show $a(U)\le q+j-\epsilon$, since $|U|/m\ge j-1/2$ for odd $k$ and $\epsilon=0$. For $j\le2$ use \eqref{eq:aU}, which also gives $a(U)\le q+1\le k/2$.
Let $j=3,4$ and take a $U$-full family of $s\ge r-j+\epsilon$ blocks. A complete list gives $a(U)\le k-1-s\le q+j-\epsilon$.

Otherwise $E\ge s$. By $\mathsf D(C_m^2)=2m-1$ partition $U$ into a minimum number $l$ of nonempty parts $U_i$ with $|U_i|\le2m$ and $\sigma(U_i)\in K$.
As $|U_i|+|U_{i'}|>2m$ for $i\ne i'$, we have $l\le j-1$. By \eqref{eq:aU},
\[
 a(U_i)\le q+1-E\le j-2+\mathbf1_{2\nmid k}-\epsilon,\qquad
 a(U)\le\sum_i a(U_i)\le
 \begin{cases}
 4&j=3,\\
 6-3\epsilon&j=4,\ 2\mid k,\\
 8-3\epsilon&j=4,\ 2\nmid k .
 \end{cases}
\]
In the last case with $l=3$, the shortest part has length at most $\lfloor4m/3\rfloor\le m+\delta$, saving one.
Together with $a(U)\le k-1$ these bounds suffice except for $(k,j,\epsilon,a(U))=(9,4,0,8)$.
Then $q=3$, $E\ge s\ge1$ and $a(U_i)\le4-E$. Attaining eight forces $E=s=1$ and coefficients $2,3,3$.
Together with the block of coefficient two their subsums cover $C_9$. Since $L-5m\ge2m-1$, a further disjoint nonempty sequence with sum in $K$ exists by \eqref{eq:DES} and can be completed to a zero-sum subsequence.

We prove $a(U)\ge\lfloor |U|/m\rfloor$ by induction, the case $|U|<2m$ being clear.
If $U$ contains no block, then $2m\le|U|\le3m-3$ and $\mathsf D(C_m^2)$ splits $U$ into two nonempty parts with sums in $K$, each of length less than $2m$. Their coefficients sum to at least two and at most $2q+2<k$.
Otherwise take a block $P\mid U$ of least coefficient and put $V=UP^{-1}$. If $|V|>3m$, then $V$ contains a block, so $a(P)\le q-1$ by (1). Hence
\[
 a(P)+a(V)\le
 \begin{cases}
 q+(q+3)& |V|\le3m,\\
 (q-1)+(q+4)&|V|>3m
 \end{cases}
 \ \le k .
\]
Equality with $k$ is impossible, so $a(U)=a(P)+a(V)\ge1+\lfloor |V|/m\rfloor\ge\lfloor |U|/m\rfloor$.
\end{proof}

In the following lemma $g\mid T$ refers to a specified occurrence of $g$.

\begin{lemma}\label{lem:labels}
Let $m\ge2$, $k\ge7$, $G=C_m\oplus C_{km}$ and $K=mG$, let $F$ be a zero-sum free sequence over $G$, and let $z$ be a generator of $K$.
Suppose that $T\mid F$, $H$ and $B_1,\dots,B_4$ have the covering and generation properties in Lemma~\ref{lem:four}, and that \eqref{eq:coef} holds for all $U\mid T$ with $\sigma(U)\in K$ and $|U|\le4m$.
Then there exist rational numbers $\psi(g)$ for the terms $g$ of $T$ and a homomorphism $\varphi:\widetilde H\to\mathbb Q/k\mathbb Z$ with $\varphi(z)=1+k\mathbb Z$ and $\varphi(g)=\psi(g)+k\mathbb Z$ for $g\mid T$ such that
\begin{equation}\label{eq:additive}
\sum_{g\mid U}\psi(g)=a(U)\qquad(U\mid T,\ |U|\le2m,\ \sigma(U)\in K).
\end{equation}
\end{lemma}
\begin{proof}
Put $c=|H|/m$. For $i=1,2$ and $x\in H$ choose a shortest $P_i(x)\mid B_i$ with $\sigma(\overline{P_i(x)})=x$, so $|P_i(x)|\le\mathsf D(H)-1=m+c-2$.
For $U,V\mid T$ of lengths at most $4m$ and sums in $K$, \eqref{eq:coef} gives
\[
 -k/2<a(U)-a(V)-(|U|-|V|)/m<k/2 .
\]
Thus $a(U)-a(V)$ is determined by $\sigma(U)-\sigma(V)$ and $|U|-|V|$.

Fix $\{i,j\}=\{1,2\}$, $R_i=TB_i^{-1}$ and $g\mid R_i$.
Choose $W\mid R_ig^{-1}$ with $\sigma(\bar W)=-x-\bar g$ and $|W|\le2m-1$. Indeed $B_jB_3$ with $g$ removed if present still covers $H$ by Lemma~\ref{lem:four}, so a shortest choice there has length at most $2m-2$. Set
\[
 \gamma_g(x)=a(gP_i(x)W)-a(P_i(x+\bar g)W),\qquad
 \psi(g)=|H|^{-1}\sum_{x\in H}\gamma_g(x).
\]
The difference is independent of $W$ by the preceding observation. If $g\nmid B_1B_2$, the averages for $i=1,2$ agree by taking $W=P_j(-x-\bar g)$ and reindexing the two sums separately.
For $h\mid B_4$ we have
\begin{equation}\label{eq:commute}
 \gamma_g(x)+\gamma_h(x+\bar g)=\gamma_h(x)+\gamma_g(x+\bar h).
\end{equation}
For distinct positions choose $W\mid B_jB_3$ avoiding $g$ with $\sigma(\bar W)=-x-\bar g-\bar h$ and $|W|\le2m-2$. Using $hW,gW$ in the first summands and $W$ in the second gives
$a(ghP_i(x)W)-a(P_i(x+\bar g+\bar h)W)$ on both sides.

For $y\in H$ fix $y=\sum_l\bar h_l$ with $h_l\mid B_4$, allowing repetitions. Put $D_y(x)=\sum_l\gamma_{h_l}(x+\sum_{t<l}\bar h_t)$.
Summing \eqref{eq:commute} yields $\gamma_g(x)-\gamma_g(x+y)=D_y(x)-D_y(x+\bar g)$. Averaging over $y$ gives
\[
 \gamma_g(x)=\psi(g)+\alpha_i(x)-\alpha_i(x+\bar g),\qquad
 \alpha_i(x)=|H|^{-1}\sum_{y\in H}(D_y(x)-D_y(0)).
\]
Define $\varphi_i(\sigma(P_i(x))+bz)=\alpha_i(x)+b+k\mathbb Z$. Since $\gamma_g(x)z=g+\sigma(P_i(x))-\sigma(P_i(x+\bar g))$, we have
\[
 \varphi_i(t+z)=\varphi_i(t)+1,\qquad
 \varphi_i(t+g)=\varphi_i(t)+\psi(g)\quad(t\in\widetilde H,\ g\mid R_i).
\]
Since $\varphi_i(0)=0$ and $\langle z,\supp(B_4)\rangle=\widetilde H$, both maps are homomorphisms agreeing on generators. Write $\varphi=\varphi_1=\varphi_2$.

To prove \eqref{eq:additive}, put $\psi(V)=\sum_{g\mid V}\psi(g)$. Removing the terms of $V$ successively and using $P_i(0)=1$ gives
\begin{equation}\label{eq:telescope}
 a(P_i(x)V)=\alpha_i(x)+\psi(V)\qquad(V\mid R_i,\ |V|\le2m,\ \sigma(\bar V)=-x).
\end{equation}
Let $D=1$ or a single term of $B_4$. For $x+y+\sigma(\bar D)=0$, applying \eqref{eq:telescope} twice to $P_1(x)DP_2(y)$ gives
$\alpha_1(x)-\psi(P_1(x))=\alpha_2(y)-\psi(P_2(y))$.
Since $\bar B_4$ generates $H$, both differences are constant, hence zero.
For $U=PQ$ as in \eqref{eq:additive} take $P$ to be its part in $B_1$, $x=\sigma(\bar P)$, $P'=P_1(x)$ and $Z=P_2(-x)$. The initial observation and \eqref{eq:telescope} yield
\[
 a(U)=a(P'Q)+a(PZ)-a(P'Z)=\psi(P'Q)+\psi(PZ)-\psi(P'Z)=\psi(U).\qedhere
\]
\end{proof}

\begin{proof}[Proof of Theorem~\ref{thm:crit}]
Assume that $S$ has no tiny zero-sum subsequence. Then $F$ is zero-sum free. Take $H,T,z,\psi,\varphi$ as in Lemmas~\ref{lem:four}--\ref{lem:labels} and put $c=|H|/m$. For $g\mid T$,
\[
 u_g=m\psi(g)\in w_g\mathbb Z,\qquad \gcd(u_g,k)=c_g ,
\]
since $\ord(g)\psi(g)\in k\mathbb Z$, $\varphi|_K$ is injective and $\ord(mg)=k/c_g$.

Write $T=AYZ$ according as $u_g=1$, $u_g\le0$ or $u_g\ge2$. Then
\begin{equation}\label{eq:AY}
 |Y|+\min\{|A|,m-1\}\le m+c-2.
\end{equation}
Otherwise $\mathsf D(H)=m+c-1$ gives a nonempty $U\mid AY$ of length at most $m+c-1$ with at most $m-1$ terms of $A$ and $\sigma(U)\in K$, contradicting $ma(U)=\sum_{g\mid U}u_g\le m-1$.

Take a maximal family of disjoint blocks in $Z$, leaving at most $\eta(H)-1=m+2c-3$ terms.
If at least $m+c-1$ remain, take one further sequence with sum in $K$ of length between $m+1$ and $\mathsf D(H)=m+c-1$.
Their product $R$ satisfies $|Z|-|R|\le m+c-2$.
Adjoin blocks from $FR^{-1}$ until $f\le3m-3$ terms remain. By Lemma~\ref{lem:coef} the total coefficient $b$ is at most $k-1$. At equality the list is complete, so $f\le\mathsf D(C_m^2)-1=2m-2$.
Each part $P$ of $R$ contributes $ma(P)-|P|$ by \eqref{eq:additive}, and $ma(P)\ge|P|$ for all other blocks. Hence
\[
 |R|\le B=\sum_{g\mid R}(u_g-1)\le mb-(L-f)\le(k+1)m-2-L.
\]
Put $t=(\Omega(m/c)-1)_+\le\Delta+2$. Since $L-|T|\le3(m-c)+t$ and $2L\ge(k+6)m-6+t$,
\[
 |A|+|Y|\ge2L-(k+5)m+2c+4-t\ge m+2c-2 .
\]
By \eqref{eq:AY}, $|A|\ge m-1$, $|Y|\le c-1$ and hence $|A|\ge m+c-1$. For $W=AR$ this gives
\[
 |W|\ge L-4m+c+3-t\ge n/3+c-1,\qquad |W|-B\ge2L-(k+5)m+c+5-t\ge m+c-1.
\]

Choose $e\mid A$ with $\mathsf v_e(A)=\mathsf h(A)$ and put $H_1=\ker\varphi$.
Since $\varphi(e)=1/m+k\mathbb Z$ has order $n$ and $n\widetilde H=0$,
\[
 \ord(e)=n,\qquad me=z,\qquad |H_1|=c,\qquad g-u_ge\in H_1\quad(g\mid T).
\]
Apply Lemma~\ref{lem:initial} to $A$ in $e+H_1$ with $\ell=m-1$, obtaining $V_0$ with $m-1\le|V_0|\le2m-3$. Start with $V=V_0$, $v=|V_0|$. While $v\le|W|-c$, let $Q$ consist of the $c$ terms of $WV^{-1}$ with least $u_g$. If any selected $u_g>1$, each unselected term in $WV^{-1}$ contributes at least one to $B$. Thus
\[
 \sum_{g\mid Q}u_g\le\max\{c,2c+B-|W|+|V|\}\le v+1.
\]
By $\mathsf D(H_1)\le c$ some nonempty $P\mid Q$ satisfies $\sigma(P)=be$, $\mathsf w(P)\le b=\sum_{g\mid P}u_g\le v+1$. Adjoin $P$ to $V$ and increase $v$ by $b$. At termination $v>|W|-c$, so $3v\ge n$.

While $v<\lfloor(n-1)/2\rfloor$, we have $|FV^{-1}|\ge L-v\ge3m-1$.
Lemma~\ref{lem:extend}(1) gives disjoint $P_1,P_2\mid FV^{-1}$ with $|P_i|\le m$, $\sigma(P_i)=b_ie$ and $\mathsf w(P_i)\le b_i\le n$.
For $j_i=\lceil b_i/m\rceil$ choose $Q_i\mid V_0$ separately with $|Q_i|=j_im-b_i$ and $\sigma(Q_i)=|Q_i|e$. Since $F$ is zero-sum free,
\[
 |P_iQ_i|<2m,\qquad \sigma(P_iQ_i)=j_iz\ne0,\qquad b_i\le mj_i=ma(P_iQ_i)\le n/2
\]
by \eqref{eq:coef}. If $\min\{b_1,b_2\}>v+1$, then $n-v\le2v+4\le b_1+b_2\le n$, so $V$ completes $P_1P_2$ to a tiny zero-sum subsequence. Thus one $P_i$ extends the interval.

Finally $v\ge\lfloor(n-1)/2\rfloor$, so Lemma~\ref{lem:extend}(2) gives $|S|=n+2m-3$ and $|V|=v$. Hence every adjoined $P$ satisfies $|P|=\mathsf w(P)=b\le m$ and $\sigma(P)=|P|e$. This proves \eqref{eq:product}.
\end{proof}

\section{Disjoint subsequences and the distribution of orders}\label{sec:count}
For positive integers $b,j$ put $e(b,j)=\mathsf t(C_b\oplus C_{jb})-(j+2)b+2$. Thus $P(b,j)$ holds if and only if $e(b,j)=0$.

For a family $\mathcal F$ of nonempty subsets of a finite set $X$, call $Y\subseteq X$ independent if it contains no member of $\mathcal F$. Write
\[
 \cd_a(\mathcal F)=|X|-\max\Bigl\{\sum_{i=1}^a|X_i|:X_1,\ldots,X_a\text{ are pairwise disjoint independent sets}\Bigr\}.
\]
We adapt \cite[Section 3]{Fr25} to partial choices. For a prime $p$, a tuple $(A_i)_{i\in C_p}$ of nonempty subsets of $C_p^2$ is \emph{zero-sum free} if $0\notin\sum_{i\in I}A_i$ for every $\varnothing\ne I\subseteq C_p$. Write $\aff(A)$ for the affine span over $\mathbb F_p$.

\begin{lemma}\label{lem:plane}
Let $p$ be a prime, let $(A_i)_{i\in\mathbb Z/p\mathbb Z}$ be a zero-sum free tuple of subsets of $C_p^2$, and let $J=\{i:0\in\aff(A_i)\}$.
Then $|J|\le p-2$.
If $|J|=p-2$ and the two sets $A_i$ with $i\notin J$ have at least two elements, then their affine spans are parallel lines, possibly equal.
\end{lemma}
\begin{proof}
In $\mathbb F_p[C_p^2]\cong\mathbb F_p[X,Y]/(X^p,Y^p)$ let $[x]$ denote the group element corresponding to $x$, and $I=(X,Y)$ the augmentation ideal. Since $x\mapsto1-[x]$ is linear modulo $I^2$, for $i\in J$ choose
\[
 \sum_{x\in A_i}c_x=1,\quad\sum_{x\in A_i}c_xx=0,\qquad
 P_i=1-\sum_{x\in A_i}c_x[x]\in I^2 .
\]
For $i\notin J$ take $P_i=1-[a_i]$ with $a_i\in A_i$. Writing $\lambda$ for the coefficient of $[0]$, we have $\lambda(\prod_iP_i)=1$ by hypothesis. Thus $I^{p+|J|}\ne0=I^{2p-1}$.

If $C_p\setminus J=\{s,t\}$, then $B(x,y)=\lambda((1-[x])(1-[y])\prod_{i\in J}P_i)$ is symmetric bilinear since $\prod_{i\in J}P_i\in I^{2p-4}$. We have $B(A_s,A_t)=\{1\}$. If $|A_s|,|A_t|\ge2$, both sets span $C_p^2$ linearly. Hence $A_s-A_s,A_t-A_t\subseteq\operatorname{rad} B$, a line.
\end{proof}

\begin{lemma}\label{lem:complex}
Let $p$ be a prime, and let the zero-sum free tuples of subsets of $C_p^2$ be ordered by inclusion in each coordinate.
The order complex of this partially ordered set admits a continuous equivariant map to a free simplicial $C_p$-complex of dimension at most $2p-3$, where $C_p$ acts by cyclic shifts.
\end{lemma}
\begin{proof}
For $J$ as above, map $(A_i)$ to $(\aff(A_i))$ if $J=\varnothing$, and to $J$ otherwise. In the first case the spans cannot all be the same point or the same line. Indeed in the latter case $A_i=v+D_iu$, $|D_i|\ge2$, and Cauchy--Davenport gives $\sum_i A_i=(\sum_i D_i)u=\langle u\rangle$.

As $J$ increases under inclusion, this defines a simplicial map to the join of the two order complexes of the images of each type (omit the second for $p=2$). The action is free since an invariant chain has fixed vertices. In the image subcomplex a face has at most $(p+1)+(p-2)$ vertices, with equality only for chains
\[
 D_0<\dots<D_p,\quad J_1<\dots<J_{p-2},\qquad
 D_i\text{ has }i\text{ lines},\quad |J_i|=i .
\]
Put $J_0=\varnothing$. The lines of $D_p$ outside $J_{p-2}$ persist in the final tuple, hence are parallel by Lemma~\ref{lem:plane}. Let $h$ be the least index for which all lines outside $J_h$ are parallel.

Collapse these faces in decreasing order of $h$. For $h>0$ delete the facet opposite $J_h$ together with its face. If $h=p-2$, exactly two of the three lines outside $J_{h-1}$ are parallel, so this facet determines $J_h$. If $h<p-2$, interchanging the indices added at steps $h,h+1$ is the only alternative. The index added at $h$ is the unique exception to parallelism, so the alternative has parameter $h+1$ and was already removed. For $h=0$ collapse along the facet opposite $D_p$, since the point of $D_{p-1}$ lies on a unique line parallel to its other lines. Each collapse is therefore along a free facet. Collapsing whole orbits gives an equivariant retraction onto a complex of dimension at most $2p-3$.
\end{proof}

\begin{theorem}\label{thm:disjoint}
Let $a\ge1$ and let $\mathcal F$ be a family of nonempty subsets of a finite set $X$.
If $\cd_a(\mathcal F)\ge3a-2$, then for every map $f:\mathcal F\to C_a^2$ there are pairwise disjoint members $B_1,\dots,B_s$ of $\mathcal F$ with $1\le s\le a$ and $\sum_if(B_i)=0$.
\end{theorem}
\begin{proof}
Suppose first that $a=p$ is prime and that no such family exists.
Order $X$ and put $\ell=|X|$, $\alpha=\ell-\cd_p(\mathcal F)$.
Write $C_p^{*j}$ for the $j$-fold join of the discrete set $C_p$. The vertices of the barycentric subdivision of $C_p^{*\ell}$ correspond to tuples of pairwise disjoint sets $X_i\subseteq X$, indexed by $C_p$ and not all empty.
Put $D=\{i:X_i\text{ contains a member of }\mathcal F\}$.
If $D=\varnothing$, map the tuple to the index containing the least element of $\bigcup_i X_i$, in factor $\sum_i|X_i|\le\alpha$ of $C_p^{*\alpha}$.
If $\varnothing\ne D\subsetneq C_p$, use the vertex $D$ of the order complex of nonempty proper subsets of $C_p$.
If $D=C_p$, apply Lemma~\ref{lem:complex} to the zero-sum free tuple $A_i=\{f(B):B\in\mathcal F,\ B\subseteq X_i\}$.
These three types occur in order along each chain. Joining the maps by barycentric coordinates gives an equivariant map to a free complex of dimension at most $(\alpha-1)+(p-2)+(2p-3)+2\le\ell-2$, omitting the first factor if $\alpha=0$.
This contradicts Dold's theorem \cite{Do83}, since $C_p^{*\ell}$ is free and $(\ell-2)$-connected.
The case $a=1$ is clear.
Let $a=bc$ with $b,c>1$, and let $H=bC_a^2\cong C_c^2$.
Let $\mathcal E$ be the family of unions of at least one and at most $b$ pairwise disjoint members of $\mathcal F$ whose values under $f$ have a sum in $H$.
For each member of $\mathcal E$ we fix one such representation and the corresponding sum.
If $X'\subseteq X$ contains no member of $\mathcal E$, then by induction in $C_a^2/H\cong C_b^2$ all but at most $3b-3$ elements of $X'$ are contained in $b$ pairwise disjoint independent sets.
Hence $\cd_{bc}(\mathcal F)\le\cd_c(\mathcal E)+c(3b-3)$, so $\cd_c(\mathcal E)\ge3c-2$.
The assertion follows by induction in $H$.
\end{proof}

Taking all singletons as $\mathcal F$ gives $\eta(C_a^2)\le3a-2$, so the bound is sharp.

\begin{corollary}\label{cor:reduce}
Let $m,k\ge1$, $n=km$, $G=C_m\oplus C_n$ and $a\mid m$.
Let $S$ be an admissibly labelled sequence over $G$ without a nonempty zero-sum subsequence of weight at most $n$, and let $x_w$ be the number of its terms with label $w$.
Then
\begin{equation}\label{eq:reduce}
\sum_{w:\,a\mid n/w}x_w\le a(\mathsf t(aG)-1)+3a-3=(k+2)m-3+a\,e(m/a,k).
\end{equation}
Consequently, a sequence of length $(k+2)m-2$ over $G$ without a tiny zero-sum subsequence contains a term whose order is not divisible by $m$, and for every prime $p\mid m$ with $P(m/p,k)$ a term whose order is not divisible by $p$.
In particular, $P(m,k)$ holds if $G$ is a $p$-group.
\end{corollary}
\begin{proof}
Restrict $S$ to the positions $X$ with $a\mid n/w$ and put
\[
 \mathcal F=\{T\subseteq X:T\ne\varnothing,\ \sigma(T)\in G[a],\ \mathsf w(T)\le n/a\},\qquad f(T)=\sigma(T).
\]
By Theorem~\ref{thm:disjoint} in $G[a]\cong C_a^2$, $\cd_a(\mathcal F)\le3a-3$. For any independent $V\subseteq X$ multiplication by $a$ preserves admissibility of the labels in $aG$. By independence its image has no nonempty zero-sum subsequence of weight at most $n/a$. Therefore
\[
 |V|\le\mathsf t(aG)-1,\qquad |X|\le\cd_a(\mathcal F)+a(\mathsf t(aG)-1).
\]
Take $a=m,p$ and use $\mathsf t(C_k)=k$. For $p$-groups use induction on $m$, since $p$ divides every order of a nonzero term.
\end{proof}

Likewise, any $(k+2)r-2$ terms over $C_r^2$ with weights dividing $k$ have a nonempty zero-sum subsequence of weight in $\{k,2k,\dots,rk\}$. For the family $\mathcal F$ of subsequences of weight $k$, $\mathsf t(C_k)=k$ applied to weights modulo $k$ gives $\cd_r(\mathcal F)\ge(k+2)r-2-r(k-1)=3r-2$.

Let $S$ and $x_w$ be as in Corollary~\ref{cor:reduce}, where $x_w=0$ if $w\nmid n$, and $x_n=0$ since $S$ has no term of weight $n$.
For $w\mid n$ let $c(w)=\gcd(w,k)$ and $d(w)=w/c(w)$.
Then $G[n/w]=d(w)C_m\oplus wC_n$.
Let $D=|S|-(k+2)m+3$ and
\[X_u=\sum_{u\mid w}x_w,\qquad Y=\sum_{d(w)>1}x_w,\qquad Y_p=\sum_{p\mid d(w)}x_w.\]
We have $m\mid n/w$ if and only if $d(w)=1$, so $D\le Y\le\sum_{p\mid m}Y_p$ by \eqref{eq:reduce} for $a=m$.

\begin{lemma}\label{lem:proj}
Let $n=km$, and let $S$ be an admissibly labelled sequence over $C_m\oplus C_n$ without a nonempty zero-sum subsequence of weight at most $n$.
Let $v\mid m$, $r\mid k$, $u=rv>1$ and $H=vC_m\oplus uC_n\cong C_{m/v}\oplus C_{n/u}$.
For every label $w$ let
\[V=\frac v{\gcd(v,d(w))},\qquad l=\lcm\Bigl(V,\frac u{\gcd(u,w)}\Bigr),\qquad q_{uw}=\frac ul,\qquad h_{uw}=l+2V-3.\]
There exists an admissibly labelled sequence $S'$ over $H$ without a nonempty zero-sum subsequence of weight at most $n/u$ which, for every $w$, contains at least $(x_w-h_{uw})/l$ terms with label $wl/u$ obtained from the terms of $S$ with label $w$.
In particular,
\begin{equation}\label{eq:proj}
\sum_wq_{uw}\bigl(x_w-\min\{x_w,h_{uw}\}\bigr)\le u\bigl((k/r+2)m/v-3+e(m/v,k/r)\bigr).
\end{equation}
\end{lemma}
\begin{proof}
Fix $w$, $c=c(w)$ and $d=d(w)$. For terms $(dx,wy)$ of label $w$ apply \eqref{eq:DES} to $(x,y)$ in $C_V\oplus C_l$. This gives disjoint nonempty blocks $U$ leaving at most $h_{uw}$ terms, with
\[
 |U|\le l,\qquad \sigma(U)\in dV C_m\oplus wl C_n\le H,\qquad \mathsf w(U)\le wl .
\]
Since $u\mid kdV=wV(k/c)$, we have $l\mid V(k/c)$, so $m/(dV)\mid n/(wl)$ and $\ord(\sigma(U))\mid n/(wl)$. Compress to sums of label $wl$ and divide all labels by $u$. Lemma~\ref{lem:compress} gives the assertion, and $|S'|\le\mathsf t(H)-1$ gives \eqref{eq:proj}.
\end{proof}

Let $T_p=\tau(n_{p'})$.
For $(v,r)=(p,1)$ we have $l=V$, and $V=p$ if and only if $p\nmid d(w)$.
By \eqref{eq:proj},
\[(p-1)Y_p+|S|\le(k+2)m-3p+p\,e(m/p,k)+\sum_{p\nmid d(w)}\min\{x_w,3(p-1)\}.\]
There are $(1+\nu_p(k))T_p$ divisors $w$ of $n$ with $p\nmid d(w)$.
Using the bound $3(p-1)$ either for all of them or only for $w\mid k$, we obtain
\begin{align}
(p-1)Y_p&\le3(p-1)\bigl((1+\nu_p(k))T_p-1\bigr)+p\,e(m/p,k)-D,\label{eq:Yp1}\\
pY_p&\le Y+3(p-1)(\tau(k)-1)+p\,e(m/p,k)-D.\label{eq:Yp2}
\end{align}

For a sequence of maximum length without a tiny zero-sum subsequence over $C_b\oplus C_{jb}$ put $D=e(b,j)$ and $Z=Y-D\ge0$.
Divide \eqref{eq:Yp1} and \eqref{eq:Yp2} by $p-1$ and $p$, respectively, and sum over the primes dividing $b$.
Since $Y\le\sum_{p\mid b}Y_p$, this gives
\begin{align}
 \Bigl(1+\sum_{p\mid b}\frac1{p-1}\Bigr)D+Z
 &\le\sum_{p\mid b}\Bigl(3\bigl((1+\nu_p(j))\tau((jb)_{p'})-1\bigr)+\frac p{p-1}e(b/p,j)\Bigr),\label{eq:rec1}\\
 D+\Bigl(1-\sum_{p\mid b}\frac1p\Bigr)Z
 &\le\sum_{p\mid b}\Bigl(3(1-1/p)(\tau(j)-1)+e(b/p,j)\Bigr).\label{eq:rec2}
\end{align}
In particular $e(p^s,j)\le3s(1-1/p)(\tau(j)-1)$ by induction on $s$.

For the rest of this section let $m\ge2$, $k\ge7$ and $D\in\{0,1\}$, and suppose that $P(d,k)$ holds for all proper divisors $d$ of $m$.
Let $S$ be a sequence of length $|S|=(k+2)m-3+D$ over $G=C_m\oplus C_n$ without a tiny zero-sum subsequence, where every term $g$ has the label $w_g$.
We give sufficient conditions for the existence of $F$ in Theorem~\ref{thm:crit}.

\begin{lemma}\label{lem:HL}
Let $m\ge2$ and $k\ge7$. Then
\begin{equation}\label{eq:H}
 H_*<20m/3,\qquad L\le km,\qquad L\le 7m-4\quad(k=7,\ m\ge4).
\end{equation}
For $k\ge8$ we have
\begin{equation}\label{eq:HL}
 L=(\lfloor k/2\rfloor+3)m-1+\delta+\Delta\le\ell_km,
 \qquad \ell_k=(k+6)/2+1/32.
\end{equation}
\end{lemma}
\begin{proof}
Put $f(i)=\lfloor(i+2)^2/4\rfloor$ and $R(x)=x-\lceil\sqrt x\,\rceil$.
We have $f(i+1)-f(i)=\lceil\sqrt{f(i)}\,\rceil$. Thus the first steps of \eqref{eq:step} follow $f$, and near the end the remainder $ms-v$ follows $R$.
For a proper divisor $s\ge3$, after $2s-3$ steps we reach $s^2-s$.
At most $m-2s+3$ steps of size $s$ bring the remainder down to $(s-1)^2$ or less.
Since $R(f(i+1))\le f(i)$ and $R(f(1))=0$, at most $2s-4$ further steps suffice.
Hence $h_s-s\le3m/2-4$ and $t_s-s\le3m/2-5$, as a remainder at least $s$ cannot vanish in one step.
These bounds hold also for $s=1,2$ when $m\ge6$, since $h_1=m-1$ and $h_2=m$ for even $m>2$.

For $s=m$ put $q=\lceil2\sqrt2\,m\rceil-4$, $j=\lceil q/2\rceil$ and $l=\lfloor q/2\rfloor$.
By considering the parity of $q$ we get
\[
 f(j-1)<m^2/2\le f(j),\qquad f(j)+f(l)=\lfloor(q+4)^2/8\rfloor\ge m^2 .
\]
After $j$ steps the remainder is therefore at most $f(l)$.
To estimate the number of remaining steps put $b_0=0$ and, for integers $u\ge0$, put
\[
 d_u=2^{u+2}-u-3,\qquad b_i=f(i+u)+i-d_u\quad(d_u\le i\le d_{u+1}).
\]
The two expressions at $d_{u+1}$ agree, since $f(d_{u+1}+u+1)-f(d_{u+1}+u)=d_{u+1}-d_u$.
Also $R(b_{i+1})\le b_i$ for all $i\ge0$, by $R(2)=0$ and
$R(f(a+1)+z+1)\le f(a)+z$ for $a\ge1$, $z\ge0$.
Since $f$ is increasing, $b_i\ge f(i+u)$ for all $i\ge d_u$. Thus $2^{u+2}\le l+3$ gives $b_{l-u}\ge f(l)$. By monotonicity of $R$,
\begin{equation}\label{eq:hsharp}
 h_m\le q-u,\qquad t_m\le q-u-v\quad(0\le v\le l-u,\ b_v<m).
\end{equation}

For $m\ge9$ choose $u=\lfloor\log_2(l+3)\rfloor-2$ and $v=\lfloor\log_2m\rfloor$.
Here $\log_2m-5/2\le u\le m/4$ and $v\le l-u$, since $\sqrt2\,m-5/2<l\le\sqrt2\,m$.
Also $b_3=8,b_4=12,b_5=17$ and $b_v\le f(2v-1)+v-1<(v+1)^2<2^v$ for $v\ge6$.
The bound $q-u-m$ dominates $3m/2-4$.
If the second maximum in \eqref{eq:lengths} is attained at $m$, then
\[
 H_*<(1+4\sqrt2)m-6-2u-v+3\log_2m\le(1+4\sqrt2)m.
\]
Otherwise $H_*<(2\sqrt2+7/2)m-11/2+2\log_2m<20m/3$, using $2\log_2m\le m/3+4$.
For $m=2,\ldots,8$, \eqref{eq:step} gives respectively
\[
 \max(h_s-s)=0,2,3,5,6,8,9,\qquad \max(t_s-s)=0,1,2,3,4,5,7.
\]
Hence $H_*=9,16,23,28,35,40,49$. For $m=9,10,11$ the same bounds in \eqref{eq:hsharp} give $H_*\le7m-4$.
Finally $\Delta-1\le2^{\Omega(m)}/32\le m/32$ by checking $\Omega(m)=5,6$ and then doubling.
Substitution in \eqref{eq:lengths} proves the assertions, using $\Delta=0$ for $m<12$.
\end{proof}

Every term of order $n$ has order $m$ modulo $K$, since $|K|=k$.
Let $z$ be the number of the terms of weight two whose order modulo $K$ is not $m$.
If $k$ is odd, then $z=x_2$ by \eqref{eq:wdc}.
Let $k$ be even, and let $g=(x,2y)$ have weight two.
For every odd prime $p\mid m$ the orders of $g$ and hence of $\bar g$ are divisible by the maximal power of $p$, and for even $m$ the order of $\bar g$ is divisible by the maximal power of $2$ in $m$ if and only if $x$ is odd.
So $z=0$ for odd $m$, and for even $m$ it is the number of the terms of weight two in $2G$.
Let $A_i=\sum_{w\le i}x_w$.
We take the $L$ terms of $S$ with least weights, where among the terms of weight two those of order $m$ modulo $K$ come first.
They form a sequence $F$ as required if for some $j\ge1$
\begin{equation}\label{eq:select}
A_j\ge L,\qquad\sum_{i'<i}A_{i'}\ge iL-n\quad(2\le i\le j),\qquad x_1+x_2-z\ge H_*\quad(\text{if }j\ge2).
\end{equation}
Indeed, let $i\le j$ be the largest weight in $F$.
Then the weight of $F$ is $iL-\sum_{i'<i}A_{i'}\le n$.
If $i=1$, then all $L\ge H_*$ terms of $F$ have order $n$, and if $i\ge2$, then at least $\min\{L,x_1+x_2-z\}\ge H_*$ of them have order $m$ modulo $K$.

For a prime $g$ we have
\begin{equation}\label{eq:x1}
x_1\ge|S|-\sum_{p\mid n}X_p,\qquad x_1+x_g\ge|S|-\sum_{\substack{p\mid n\\p\ne g}}X_p-X_{g^2}.
\end{equation}
We may also take terms of weight one followed by terms of weight $g$, provided that
\begin{equation}\label{eq:xg}
x_1\ge\max\{H_*,(gL-n)/(g-1)\},\qquad x_1+x_g\ge L.
\end{equation}
For every prime $p\mid n$ we have $X_p\le U_p$, where
\begin{equation}\label{eq:Up}
U_p=\begin{cases}2m-3+T_p+\left\lfloor\frac{p\,e(m,k/p)-D}{p-1}\right\rfloor&\text{if }p\mid k,\\3(T_p-1)-D&\text{if }p\nmid k.\end{cases}
\end{equation}
We put $U_p=0$ for $p\nmid n$.
For $p\mid k$ we use \eqref{eq:proj} with $(v,r)=(1,p)$, where $\min\{x_w,h_{pw}\}\le p-1$ for the $T_p$ labels $w$ prime to $p$.
For $p\nmid k$ we have $X_p=Y_p$ and use \eqref{eq:Yp1}.
\section{Prime powers and small first invariant factors}\label{sec:pp}

In the next lemma the weights are assigned integers.
\begin{lemma}\label{lem:parity}
Let $q$ be an odd prime power, and let $R$ be a sequence over $C_q^2$ of length at least $3q-2+(q-1)/2$ whose terms have weight one or two.
Then $R$ has a nonempty zero-sum subsequence of odd weight at most $q$ or of even weight at most $2q$.
\end{lemma}
\begin{proof}
Suppose otherwise. Pairing terms of weight one and applying \eqref{eq:DES} to their sums and the terms of weight two gives $\lfloor\mathsf w(R)/2\rfloor\le3q-3$. Write $q=p^\alpha$ and lift $g_i$ to $x_i=(g_i,w_i\bmod q)\in C_q^3$, where $w_i$ is its weight. The augmentation ideal $I$ of $\mathbb F_p[C_q^3]$ satisfies $I^{3q-2}=0$, being generated by three elements with vanishing $q$-th powers. Taking the coefficient of $[0]$ in $\prod_i(1-[x_i])$ gives $\mathsf D(C_q^3)\le3q-2$.

Every nonempty zero-sum subsequence $U$ of the lift has weight $3q,4q$ or $5q$, hence is minimal. Weight $4q$ would give, after pairing, a zero-sum sequence of length $2q$ over $C_q^2$. It splits by \eqref{eq:DES}, and the shorter part has even weight at most $2q$. Let $a$ count the terms of weight one in $U$. Then $a$ is odd and
\[
 2|U|=\mathsf w(U)+a,\qquad
 |U|\le\begin{cases}3q-2&(\mathsf w(U)=5q),\\2q-1&(\mathsf w(U)=3q),\end{cases}
 \qquad 1\le a\le q-2 .
\]
Indeed, a splitting over $C_q^2$ in the second case would give parts of opposite parity with total weight greater than $3q$.

Put $r=(q-1)/2$, $u=r+1$, $\epsilon_i=\mathbf1_{w_i=1}$. In $\mathbb F_p[C_q^3][T]/(T^q)$ let
\[
 P=(1+T)^{-u}\prod_i\bigl(1-[x_i](1+T)^{u\epsilon_i}\bigr),\qquad
 [T^r]P\in I^{|R|-r}=0.
\]
Since $(1+T)^q=1$, each $U$ contributes $\pm(1+T)^{u(a-1)}=\pm(1+T)^{(a-1)/2}$ of degree less than $r$ to the coefficient of $[0]$. The empty subsequence contributes $(1+T)^{-u}=(1+T)^r$, a contradiction.
\end{proof}

\begin{proposition}\label{prop:k2}
Let $m$ be a prime power.
Then $\mathsf t(C_m\oplus C_{2m})=4m-2$.
\end{proposition}
\begin{proof}
Induct on $m$, starting with \cite{LK89}. By Corollary~\ref{cor:reduce} take $m=p^a$ with $p$ odd. Suppose $S$ of length $4m-2$ has no tiny zero-sum subsequence. By $P(m/p,2)$ and Corollary~\ref{cor:reduce} some $z\mid S$ has order two. Since $Y=Y_p\le2$ by \eqref{eq:Yp2}, the subsequence $R$ of terms of orders $m,2m$ has length at least $4m-4\ge3m-2+(m-1)/2$.
By Lemma~\ref{lem:parity} modulo $K=\langle z\rangle$ there is a nonempty $U\mid R$ with $\sigma(U)\in K$ and
\[
 \sigma(U)=\epsilon z,\qquad \epsilon=\mathsf w(U)\bmod 2,\qquad
 \mathsf w(Uz^\epsilon)=\mathsf w(U)+m\epsilon\le2m .
\]
Indeed, only terms of order $2m$ in $R$ have nonzero $2$-component. Thus $Uz^\epsilon$ is tiny and zero-sum, a contradiction.
\end{proof}

\begin{proposition}\label{cor:k7pp}
Let $m=p^a$ be a prime power. Then $P(m,7)$ holds and every sequence of length $9m-3$ over $C_m\oplus C_{7m}$ without a tiny zero-sum subsequence contains a product as in \eqref{eq:product}.
\end{proposition}
\begin{proof}
Induct on $a$ from \cite{LK89}. Let $|S|=9m-3+D$, $D\in\{0,1\}$, with no tiny zero-sum subsequence. By \eqref{eq:Yp2}, $(p-1)Y\le3(p-1)-D$. Compressing terms of weight one modulo $G[m]$ and applying Theorem~\ref{thm:square} gives
\[
 3m-3\ge x_7+\lfloor x_1/7\rfloor=9m-3+D-Y-\lceil6x_1/7\rceil,\qquad
 x_1\ge7m-1+D-Y-\lfloor(Y-D)/6\rfloor\ge7m-4+2D.
\]
For $m\ge4$ we have $x_1\ge L$ by Lemma~\ref{lem:HL}. For $m=2,3$ we have $L=7m-3$. If $Y=3$, these three terms lie in $K$ and have weight $m$. Since $x_1-3m\ge3m-2$, four disjoint blocks of weight-one terms modulo $K$ together with them give a tiny zero-sum subsequence by $\mathsf D(K)=7$. Hence $Y\le2$ and again $x_1\ge L$. Theorem~\ref{thm:crit} gives $D=0$ and \eqref{eq:product}.
\end{proof}

\begin{proposition}\label{prop:five}
Let $m=p^a$ with $p\ne5$ prime and $a\ge1$, and assume $P(m/p,5)$.
Suppose $S$ has length $7m-2$ over $G=C_m\oplus C_{5m}$ and contains no tiny zero-sum subsequence. Let $F$ consist of its terms of order $5m$.
Then $5m-1\le|F|\le6m-3$, $\mathsf h(\bar F)\le m$, and $|F_{g+J}|\le m+|J|-2$ for every $g\in G$ and every $J\le G[m]$ with $|J|\mid m$.
There is a term $z\mid S$ of order five such that every nonempty $U\mid F$ with $|U|\le5m$ and $\sigma(U)\in K$ satisfies
\[
 \sigma(U)=a(U)z,\qquad 1\le a(U)\le4,\qquad
 \lfloor |U|/m\rfloor\le a(U)\le\lceil |U|/m\rceil .
\]
In particular $|U|\notin\{4m,5m\}$.
\end{proposition}
\begin{proof}
Corollary~\ref{cor:reduce} gives a term $z$ of order five. As in Proposition~\ref{cor:k7pp}, $Y\le2$ and the terms $E$ of order $m$ satisfy $7m-4-|F|\le|E|\le3m-3-\lfloor|F|/5\rfloor$. Thus $|F|\ge5m-2$, with $|E|=2m-2$ in case of equality.
Every block of $F$ modulo $K$ extends to three disjoint blocks by $\eta(C_m^2)=3m-2$. Their sums and $z$ are zero-sum free in $K$, so all equal $z$ by \cite[Theorem 8]{SC07}. Four blocks are impossible, whence $|F|\le6m-3$.

If $|F_{g+J}|\ge m+|J|-1$, Lemma~\ref{lem:initial} gives $V_0$ of length between $m$ and $2m-2$ realizing $[0,|V_0|]$ along some $e$. In particular $me=z$. At least $3m$ terms of $F$ remain, so another block and $z$ extend the interval to at least $3m$, contrary to Lemma~\ref{lem:extend}(2). Thus $\mathsf h(F)\le m-1$ by taking $J=\{0\}$. Among $m+1$ terms congruent modulo $K$ any $m$ would sum to $z$, forcing all to coincide. Hence $\mathsf h(\bar F)\le m$.

If $|F|=5m-2$, let $xy\mid F$ with $x\equiv y\pmod{G[m]}$. Any four other terms cover $G/G[m]\cong C_5$ by their subsequence sums, so some $Q\mid F(xy)^{-1}$ of length at most four makes both $\sigma(xQ)$ and $\sigma(yQ)$ lie in $G[m]$.
At least $5(m-2)$ terms remain. Compress $m-2$ further disjoint subsequences of length at most five into $G[m]$.
Their sums, $E$ and either of the two sums involving $Q$ give $3m-3$ terms without a tiny zero-sum subsequence. By Theorem~\ref{thm:square} the last term is determined by the others, also for $m=2$ since all three nonzero elements occur. Hence $x=y$, giving $|F|\le4(m-1)$, a contradiction.

For $r=\lceil |U|/m\rceil\le3$ the remaining $(5-r)m-1$ or more terms give $3-r$ disjoint blocks. Together with $z$ they force $a(U)\le r$, since otherwise $5-a(U)$ copies complete $U$ to a tiny zero-sum subsequence.
For the lower bound use induction, starting with $|U|<2m$. Removing a block decreases $a(U)$ by one since $\sigma(U)\ne0$. If there is no block, $2m\le|U|\le3m-3$ and $\mathsf D(C_m^2)=2m-1$ splits $U$ into two parts with sums in $K$, both of lengths strictly between $m$ and $2m$. Their coefficients sum to between two and four. Finally $|U|=4m$ would make $Uz$ tiny and zero-sum, and $|U|=5m$ contradicts the lower bound.
\end{proof}

\begin{proposition}\label{prop:m23}
For $m\in\{2,3\}$ and $1\le k\le7$ we have $P(m,k)$.
\end{proposition}
\begin{proof}
By Theorem~\ref{thm:square}, Corollary~\ref{cor:reduce} and Proposition~\ref{prop:k2} we may assume that $k\ge3$ and that $C_m\oplus C_{km}$ is not a $p$-group.
For primes $k\le7$ we use \cite[Theorem 1.4]{FGPWZ13} if $m=2$ and \cite[Theorem 2]{Wa20} if $m=3$.
Thus $(m,k)\in\{(2,6),(3,4),(3,6)\}$ and $P(m,k/p)$ holds for $p\mid k$. Suppose $|S|=n+2m-2$ with no tiny zero-sum subsequence. Let $T$ consist of its terms of order $n$. Taking $\lfloor x_w/p\rfloor$ groups for each $p\nmid w$ in \eqref{eq:proj} with $(v,r)=(1,p)$ gives
\begin{equation}\label{eq:Xpmod}
(p-1)X_p\le(2m-3)p-(2m-2)+\sum_{p\nmid w}(x_w\bmod p).
\end{equation}

Take disjoint nonempty $U_1,\ldots,U_r\mid S$ of weight at most $m$ with sums in $K$. These sums are zero-sum free by $\mathsf D(K)=k$, so $r<k$. For $r>k/2$, \cite[Theorem 8]{SC07} gives, after reordering,
\[
 \sigma(U_i)=t_ih,\qquad \langle h\rangle=K,\qquad
 1\le t_1\le\cdots\le t_r,\qquad
 (r-i)(t_{i+1}-1)\le\sum_j(t_j-1)\le k-1-r<r-1\le i(r-i)
\]
for $1\le i<r$. Thus $t_{i+1}\le i$. No $U_i$ can equal $g^m$ with $\ord(g)=n$, $mg=h$, since starting with this power and adjoining the others in order realizes $[0,m\sum_jt_j]$, contrary to Lemma~\ref{lem:extend}(2).

Let $(m,k)=(2,6)$. By \eqref{eq:Xpmod}, $X_2\le2$, $2X_3\le7$, $|T|\ge9$. Pair within the two possible $K$-cosets of $T$ (the second coordinate is odd). Then $r\ge4$ and all sums are $h$ except possibly one $2h$. Two pairs in one coset have sum $h$. Repartition them arbitrarily. An unchanged sum $h$ still determines the generator since $\ord(2h)=3$. The new coefficients sum to two modulo six and at most five, so both are one. All four terms coincide, a contradiction.

For $m=3$ put $v=x_3$ for $k=4$, $v=0$ for $k=6$, and $y=|S|-|T|-v$. By \eqref{eq:Xpmod},
\[
 \begin{array}{ll}
 k=4:& y=X_2\le2+(x_1\bmod2)+(v\bmod2)\le4,\\
 k=6:& X_2\le5,\quad X_3\le4,\quad |T|\ge13 .
 \end{array}
\]
For $k=6$, $\eta(C_3^2)=7$ gives three disjoint blocks of $T$ modulo $K$. A term $g$ of order two lies in $K$ and would give a tiny zero-sum subsequence by $\mathsf D(K/\langle g\rangle)=3$ and $9+9=n$. Hence $x_9=0$ and
\[
 X_2\le2+(x_1\bmod2)+(x_3\bmod2)\le4,\qquad y\le X_2+X_3\le8 .
\]
Equality $y=8$ gives $x_1=14$ and $X_2\le3$, so $y\le7$.

Take a maximum of $s$ disjoint pairs in $T$ with opposite images modulo $K$. The unpaired terms occupy at most four cosets, at most three for $k=6$ since their second coordinates are prime to three. Take maximal disjoint triples within these cosets, then further triples with sum in $K$ until at most six terms remain. Include also the $v$ singletons of order four for $k=4$. Thus
\[
 |T|\le3(r-v)-s+6,\qquad 1\le k-r\le\lfloor(y+2-2v-s)/3\rfloor .
\]
Hence $r=3$, $v\le1$ for $k=4$, and $r\ge3$ for $k=6$.

If $r>k/2$, parity of the second coordinate and $k-r-1\le1$ give sum $2h$ for each pair and $h$ otherwise, with $s\le k-r-1$. Four unpaired terms in one coset allow an exchange between a triple there and a fourth term. At least $r-s-2\ge1$ unchanged sums $h$ fix the generator, so the triple still sums to $h$. Thus it is a forbidden $g^3$. Consequently for $k=6$ we have $15\le|T|\le2s+9\le11$. For $k=4$, $s=0$ and $|T|\le12$ force $v=1$, $|T|\ge11$. Three triples and one singleton contradict $r=3$.

Finally $k=6$, $r=3$ give $y=7$, $s=0$, $|T|=15$. Exactly two unused terms lie in each of three cosets, and every triple lies in one coset. The zero-sum free list of odd sums is $(h,h,h)$ or $(h,h,3h)$ for a generator $h$. Prefer the latter if possible. Exchanging any term of a triple of sum $h$ with either unused term in its coset preserves the sum, since the other sums $h,3h$ exclude $-h,3h$ in the latter case. Thus $g^5\mid T$ with $3g=h$. In the first case $g^3$ and two triples realize $[0,9]$, in the second $g^5$ and one further triple of sum $h$ realize $[0,8]$. Both contradict Lemma~\ref{lem:extend}(2).
\end{proof}

\section{The ratios \texorpdfstring{$7,8,9,10$ and $12$}{7, 8, 9, 10 and 12}}\label{sec:sel}
Let $m\ge2$, $k\ge7$, $D\in\{0,1\}$ and $N=(k+2)m-3+D$. Assume $P(d,k)$ for every proper divisor $d$ of $m$. Let $S$ be a sequence of length $N$ over $G=C_m\oplus C_{km}$ without a tiny zero-sum subsequence, with the original weights $w_g$.
For $b\mid m$ write
\[
 Z_b=\sum_{w\nmid kb}x_w,\qquad X_{r,b}=\sum_{w\mid kb,\ r\mid w}x_w .
\]
In particular $Z_1=Y$. We use the following estimates also in Section~\ref{sec:proofs}.

\begin{lemma}\label{lem:pass}
Let $b\mid m$ and let $p\mid m$ be a prime not dividing $b$. For each $w\mid kb$ either stop at $w$ or choose a prime $q$ with $qw\mid kb$.
Put $h=p-1$. Assign a loss of $3h$ to a stop, $3h-\lfloor3h/q\rfloor$ to a step from $w$ to $qw$ if $\nu_q(w)<\nu_q(k)$, and $3h/2+1$ to a step with $q=2$ and $\nu_2(w)\ge\nu_2(k)$. Use only these steps.
If $E_p$ is the sum of the losses, then
\begin{equation}\label{eq:shortpass}
 pY_p\le Z_b+E_p-3(p-1)-D.
\end{equation}
\end{lemma}
\begin{proof}
Keep the $Y_p$ terms separately in $pG$. In addition use all $N-Z_b$ terms with labels dividing $kb$. These labels have $p\nmid d(w)$. Process them in increasing order. At label $w$, including terms received from smaller labels, apply the proof of Lemma~\ref{lem:proj} with $(v,r)=(p,1)$. Each block uses at most $p$ terms and gives a sum in $pG$ of order dividing $n/(pw)$. After division of the labels by $p$ it has label $w$. There remain $s\le3h$ terms at this label.

We may stop at $w$ and lose $s$ terms. Alternatively, let $qw\mid kb$ with $q$ prime. Form disjoint groups of at most $q$ of the remaining terms whose sums belong to $G[n/(qw)]$. Give each sum label $qw$ and use it when this label is reached. If there are $j$ groups, the loss at $w$ is $s-j$. Indeed, if $u$ terms were present and $v$ blocks were sent to $pG$, then $u\le pv+s=pv+j+(s-j)$. Summing cancels all the terms passed on. Each replacement preserves admissibility and represents total weight at most the new label.

If $\nu_q(w)<\nu_q(k)$, then among any $q$ terms such a group exists. Write their second coordinates as $wy$ and select a nonempty subsequence for which the sum of the $y$'s is divisible by $q$. The first coordinates already have order dividing $n/(qw)$. Thus $j\ge\lfloor s/q\rfloor$ and the loss is at most $3h-\lfloor3h/q\rfloor$. For $q=2$ and $\nu_2(w)\ge\nu_2(k)$ the group $G[n/w]/G[n/(2w)]$ has rank at most two and exponent at most two. Among four terms there is a suitable singleton or pair, so $j\ge\lceil(s-3)/2\rceil$ when $s\ge3$. The loss is at most $3h/2+1$ since $p$ is odd in this case.

Every stop costs at most $3h$. Thus the resulting sequence in $pG$ has at least $Y_p+(N-Z_b-E_p)/p$ terms and no tiny zero-sum subsequence.
Now $P(m/p,k)$ gives $pY_p+N-Z_b-E_p\le(k+2)m-3p$, as desired.
\end{proof}
\begin{lemma}\label{lem:twolevels}
For even $k$ let $j=\nu_2(k)$, $a=\nu_2(m)$, $Z=Z_{2^a}$ and $R=Y-Z$. Then
\begin{equation}\label{eq:twolevels}
 R+z\le Z+(j+2)\tau(k_{2'})-3-D,\qquad
 Y_2+z\le(j+2)T_2-3-D .
\end{equation}
Here $Y_2=0$ when $m$ is odd.
\end{lemma}
\begin{proof}
If $m$ is odd, $R=z=0$ and the assertions follow directly. Let $a=\nu_2(m)\ge1$. First use just the $N-Z$ terms whose weights divide $k2^a$. Keep all terms in $2G$ separately, including the $R$ terms with $2\mid d(w)$ in this family and the $z$ terms.

Fix an odd part $t$ of the orders. A term outside $2G$ has order $2^it$ with $a\le i\le a+j$. At each level pair terms in the same coset of $2E_i$ in $E_i=G[2^it]$. Each pair has sum in $2G$ of order dividing $2^{i-1}t$ and we assign its sum the label $n/(2^{i-1}t)$, equal to the total label of the pair. In the $2$-primary part $C_{2^a}\oplus C_{2^i}$ of $E_i$, the second coordinate is odd for $i>a$. For $i<a+j$ the first coordinate is odd, since the second coordinate in $G$ is even. Thus at most two cosets occur at either end and only one at an intermediate level.

Start at the top. If two terms remain there, their first coordinates have opposite parity. Their sum is outside $2G$ and its $2$-part has order $2^i$ for some $a\le i<a+j$. Use the sum at this lower level with assigned order $2^it$, since the original two terms have cross number at most $1/(2^it)$. Its odd part need only have order dividing $t$. This replacement costs one term, as does discarding a single term left at the top. The other levels leave at most $(j-1)+2$ terms in all. Consequently the number of terms outside $2G$ minus twice the number of blocks made from them is at most $j+2$ for fixed $t$.

There are $\tau(k_{2'})$ possible $t$ in the family. Expanding the blocks preserves the bound on cross numbers. Hence $P(m/2,k)$ gives
\[
 N-Z+R+z-(j+2)\tau(k_{2'})\le(k+2)m-6.
\]
Using the whole sequence instead, replace $Z,R,\tau(k_{2'})$ by $0,Y_2,T_2$. This proves both bounds.
\end{proof}

\begin{lemma}\label{lem:lines}
For $b\mid m$ and a prime power $r=p^j\mid k$ with $j\ge1$,
\begin{equation}\label{eq:lines}
 X_{r,b}\le 2m-3+\tau((kb)_{p'})
 +\left\lfloor\frac{Z_b-D+r(m/b)e(b,k/r)}{r-1}\right\rfloor .
\end{equation}
\end{lemma}
\begin{proof}
Restrict to the labels dividing $kb$. Keep the $X_{r,b}$ terms separately in $H=C_m\oplus rC_n$. For $t\mid(kb)_{p'}$ pass from $tp^i$ to $tp^{i+1}$ for $0\le i<j$ as in the proof of Lemma~\ref{lem:pass}, using groups of at most $p$ terms and discarding at most $p-1$ terms at each step. Giving a term at level $i$ the value $p^i$, the value cannot decrease in a combination. The discarded value for fixed $t$ is at most $(p-1)\sum_{i<j}p^i=r-1$. If $V$ terms result in $H$, then
\[
 rV\ge N-Z_b+(r-1)X_{r,b}-(r-1)\tau((kb)_{p'}).
\]
After division by $r$ the labels divide $kb/r$. Thus \eqref{eq:reduce} in $H$ with divisor $m/b$ gives $V\le(k/r+2)m-3+(m/b)e(b,k/r)$. Substitution proves the result.
\end{proof}

\begin{proposition}\label{prop:seven}
For every $m\ge1$ we have $P(m,7)$. If $m\in\{10,15\}$, every sequence of length $9m-3$ over $C_m\oplus C_{7m}$ without a tiny zero-sum subsequence contains a product as in \eqref{eq:product}.
\end{proposition}
\begin{proof}
We proceed by induction on $m$, starting with \cite{LK89} and Proposition~\ref{cor:k7pp}.
Let $S$ have length $N=9m-3+D$ and no tiny zero-sum subsequence, where $D=0$ for $m=10,15$ and $D=1$ otherwise. For $D=0$ assume that \eqref{eq:product} fails. Indeed, if every such sequence contains this product, the interval it realizes and Lemma~\ref{lem:extend}(2) exclude an extension by one term, proving $P(m,7)$.
Write
\[
 7m=7^t\prod_{i=1}^r p_i^{a_i},\quad 7\ne p_i,\quad p_1<\cdots<p_r,\qquad
 s=\sum_i a_i,\quad T=\sum_{w>1,\ 7\nmid w}x_w,\quad d=7m-x_1,\quad R=7m-L.
\]
Compressing the weight-one terms modulo $G[m]$ in groups of at most seven and using Theorem~\ref{thm:square}, we obtain
\begin{equation}\label{eq:seven}
 N-x_1-T+\lfloor x_1/7\rfloor\le3m-3,\qquad d\le T+\lfloor(T-D)/6\rfloor+1-D.
\end{equation}
For $p\mid m$, Lemma~\ref{lem:pass} with $b=1$ and the step from $1$ to $7$ gives
\begin{equation}\label{eq:sevenp}
 pY_p\le Y+c_p,\qquad c_p=3(p-1)-\lfloor3(p-1)/7\rfloor-D .
\end{equation}

First suppose $D=1$. By Theorem~\ref{thm:crit} we may assume $d>R$. By \eqref{eq:H}, \eqref{eq:hsharp} and the proper divisor bounds in Lemma~\ref{lem:HL}, $R\ge m/3$ and
\begin{equation}\label{eq:room}
\begin{array}{c|rrrrrrrrrrr}
 m&10&14&15&18&20&22&24&42&66&78&90\\ \hline
 u&1&2&2&2&2&3&3&3&4&4&5\\
 v&3&3&3&4&5&5&6&9&12&12&14\\
 R\ge&7&9&9&11&12&13&13&23&35&39&46
\end{array}
\end{equation}
Here $(b_3,b_4,b_5,b_6,b_9,b_{12},b_{14})=(8,12,17,22,41,65,84)$.
For $r\ge5$, \eqref{eq:Up} gives
\[
 \frac Tm\le\frac{\sum_i X_{p_i}}m\le\frac{3r(t+1)\prod_i(a_i+1)}{2m}
 \le\frac{15\cdot32}{2\cdot3\cdot5\cdot11\cdot13}<\frac18 ,
\]
since increasing an exponent or adjoining a prime decreases the bound. This contradicts \eqref{eq:seven}.

Let $r\le4$. Applying \eqref{eq:proj} with $(v,r)=(p_i,1)$, we get
\begin{equation}\label{eq:sevenXp}
 X_{p_i}\le-\frac1{p_i-1}+\sum_{w>1,\ p_i\nmid w}\min\{3,x_w/(p_i-1)\}.
\end{equation}
For $w>1$ put $I=\{i:p_i\mid w\}$ and $c=|I|-\mathbf1_{7\nmid w}$. Since $\sum_i X_{p_i}=T+\sum_{w>1}cx_w$,
\begin{equation}\label{eq:sevenT}
 T\le-\sum_i\frac1{p_i-1}+3\{rt+s(r-1)\}
 +\begin{cases}
 0&r\le2,\\
 3st/2&r=3,\\
 9st/4+(3/2)\sum_{i<j}a_ia_j&r=4.
 \end{cases}
\end{equation}
Indeed, powers of single primes give the term $3\{rt+s(r-1)\}$. For $c\ge2$ we have $\sum_{i\notin I}1/(p_i-1)\le3/2$. For $c=1$, using $2,3,5$ gives
$\sum_{i\notin I}\min\{3,x_w/(p_i-1)\}-x_w\le0,0,3/2,9/4$ for $r-|I|=0,1,2,3$, respectively, by maximizing at $0$ or $3$.
There are $st$ such labels with $|I|=1$ and $\sum_{i<j}a_ia_j$ with $|I|=2$.

For $r=4$ or $t\ge2$, \eqref{eq:seven} and \eqref{eq:sevenT} give the following bounds at the least exponents.
\[
\begin{array}{c|rrrr}
(r,t)&(4,1)&(3,2)&(2,2)&(1,2)\\\hline
 m\ge&330&210&42&14\\
 d<&77&105/2&21&7
\end{array}
\]
Increasing an exponent at least doubles $m$ and at most doubles the upper bound obtained on omitting the negative term in \eqref{eq:sevenT} and multiplying by $7/6$. Use \eqref{eq:room} at $42,14$. For $r=1$, $d<7t/2$. If $m\ne14$, use $m\ge21$ at $t=2$ and $m\ge2\cdot7^{t-1}$ for $t\ge3$. For $r=2$ the next minima $m=70,84,294$ for $(t,s)=(2,2),(2,3),(3,2)$ give $d<21,49/2,28$, respectively.

Let $t=1$. For $r=3$ we have $d<21/2+35s/4$. If $6\nmid m$, then $m\ge110\cdot2^{s-3}$, sufficient by integrality. If $6\mid m$ and an odd prime is repeated, then $m\ge90\cdot2^{s-4}$. At $s=4$ use \eqref{eq:room} at $90$ and $m\ge150$ otherwise. This leaves $m=2^\alpha\cdot3q$ with $\alpha\ge1$, $q\ge5$ prime and $q\ne7$.

For $r=2$ write $m=p^\alpha q^\beta$, $p<q$. By \eqref{eq:sevenp} and $T\le Y\le Y_p+Y_q$,
\begin{equation}\label{eq:sevenpair}
 Y\le\frac{qc_p+pc_q}{pq-p-q},\qquad
 \begin{array}{c|rrrr}
 (p,q)&p\ge3&(2,q),\ q\ge11&(2,5)&(2,3)\\\hline
 Y\le&7&8&10&16\\
 d\le&8&9&11&18
 \end{array}
\end{equation}
Here $c_2=2,c_3=5,c_5=10$, and $c_p\le18(p-1)/7$. For $p\ge3$ except $(3,5)$ use $1/p+1/q\le10/21$.
By \eqref{eq:room} and \eqref{eq:sevenpair} only $6,12,18,24,36,48$ remain. At $36$ use \eqref{eq:hsharp} with $(u,v)=(3,8)$, $b_8=34$, giving $R\ge19$. For $m=24,48$, \eqref{eq:sevenXp} gives
$Y\le5+\min\{3,x_{21}\}+(Y+5)/3$, so $T\le Y-x_{21}\le11$ and $d\le12\le R$.

It remains to treat $m=6,12,18$ and $m=2^\alpha\cdot3q$ as above for $D=1$, and $m=10,15$ for $D=0$.
Here $7\nmid m$, $x_1+x_7=N-Y$ and $Y_p=X_p$ for $p\mid m$.
Let $m=pa$. Retain the $Y_p$ terms in $pG$. For each weight $w=1,7$, and optionally other $w$ prime to $p$, compress groups of at most $p$ terms of weight $w$ into $pG$, leaving at most $3p-3$ terms by $\eta(C_p^2)=3p-2$. Each sum has order dividing $7a/w$. The resulting sequence $S_p$ has no tiny zero-sum subsequence. By induction,
\begin{equation}\label{eq:sevenlength}
 N-Y-6(p-1)+pY_p\le p|S_p|\le p(9a-3).
\end{equation}
Suppose $|S_p|=9a-3$ and every such sequence over $pG$ contains a product as in \eqref{eq:product} with $m$ replaced by $a$. By Corollary~\ref{cor:large},
$a\mid\ord(z)$ for all $z\mid S_p$, some $h$ of order $7a$ satisfies $v=\mathsf v_h(S_p)\ge4a-1$, and $\mathsf v_z(S_p)\equiv-1\pmod a$ whenever $\mathsf v_z(S_p)>2a-2$.
Only single terms of weight $p$ and groups of weight-one terms give $h$. For $a\ge3$, if two groups of size $p$ in one coset both give $h$, any repartition into two such groups gives
$v-2\le v'\le v$, $v'\equiv v\pmod a$, since $v-2>2a-2$. Thus $v'=v$, and interchanging terms shows that all $2p$ coincide.

A group $g^p$ of weight-one terms giving $h$ is impossible. Indeed, the other $v-1$ preimages of $h=pg$ extend $[0,p]$ along $g$ to $[0,pv]$, where $pv\ge\lfloor(7m-1)/2\rfloor$.
Lemma~\ref{lem:extend}(2) forces $D=0$ and all preimages to have length $p$. The first $a$ groups, starting with $g^p$, then realize every $i\in[0,m]$ by $i$ terms, so they form $V_0$ in \eqref{eq:product} and the remaining groups give the $T_i$, a contradiction.

Let $m\in\{6,10,18,30\}$. Within each nonzero coset of $2G$ pair terms of each odd weight $w$, leaving $r_w$ unpaired in all three cosets. We claim
\begin{equation}\label{eq:pairs7}
 N-Y-6+2Y_2\le2|S_2|=N+Y_2-\sum_{2\nmid w}r_w\le9m-8,\qquad 2Y_2\le Y+1-D .
\end{equation}
Otherwise $|S_2|=9a-3$ and \eqref{eq:product} holds by Proposition~\ref{cor:k7pp} or induction at $a=15$. By \eqref{eq:Up}, $Y_2\le8,9,14,20$, respectively. At least $4a-1-Y_2$ pairs give $h$, at most one per coset. Thus $m=6$, $Y_2=8$ and
$r_1+r_3+r_7+r_{21}=52+8-2\cdot24=12$.
Exchanging either term of a pair giving $h$ with the unused weight-one term in its coset preserves $v$, so the pair is constant, a contradiction.
For $m=18$, \eqref{eq:sevenp} and \eqref{eq:pairs7} give $Y\le Y/2+(Y+5)/3$, hence $Y\le10$ and $d\le11\le R$.

For $m=10,15$ we have $D=0$. By \eqref{eq:sevenp} and \eqref{eq:pairs7},
$Y\le(Y+11)/5+(Y+1)/2$ at $10$ and $Y\le(Y+11)/5+(Y+6)/3$ at $15$. Hence $Y\le9$ and $d\le11$.
If $m=10$ and $d\ge10$, then $T\ge8$ and $Y\ne8$ since $Y_2+Y_5\le4+3$ at $8$. Thus $Y=9$, $Y_5=4$, $(x_1,x_7)=(60,18)$ or $(59,19)$, giving
$15\ge |S_5|\ge4+\lceil(x_1-12)/5\rceil+\lceil(x_7-12)/5\rceil=16$.
Hence $d\le9$ at $10$. For $m=10,15$, respectively, \eqref{eq:step}--\eqref{eq:lengths} give $(H_*,L)=(61,63),(92,96)$. If $x_1<L$, then $L-x_1\le2$ and $x_{m/5}\ge T-Y_5\ge2$. Complete to $L$ terms with weight $m/5$ and apply Theorem~\ref{thm:crit}.

For $m=6$ assume $x_1<L=37$. Put $u=Y-2Y_2\ge0$ and $j=3Y_3-Y\le5$. By $d\ge6$ and $Y\le Y_2+Y_3$,
\[
 6\le T\le Y\le Y+3u\le2j\le10,\qquad
 23\ge|S_2|\ge(46-u)/2>22,\qquad 15\ge|S_3|\ge(40+j)/3>14 .
\]
The retained terms and the pairs of weights one and seven already give $23$ terms in $2G$. Thus no weight-three pair can be added and $x_3\le3$. In $3G$ every term has even order by Proposition~\ref{cor:k7pp} and Corollary~\ref{cor:large}, whence $x_6=0$. Since $x_7\ge16-Y$, the number of terms of order two is at least
$x_{21}+(x_7-6)/3\ge Y_3-3+(10-Y)/3=(j+1)/3>1$.
Corollary~\ref{cor:large} in $3G\cong C_2\oplus C_{14}$ gives $h^{13}\mid S_3$, $\ord(h)=14$, leaving exactly two terms of order two. A retained term fixes $h$ since $x_3=Y_3-x_{21}\ge1$. As $x_1\ge31>8\cdot3$, four weight-one terms lie in one coset of $3G$. Any three can be chosen first and must sum to $h$, both terms of order two being accounted for. Thus all four coincide, giving the excluded $g^3$.

For $m=12,30$ we claim that
\begin{equation}\label{eq:triples7}
 3Y_3\le Y+2.
\end{equation}
Otherwise \eqref{eq:sevenlength} gives $3m-3\ge|S_3|\ge(9m-14+3Y_3-Y)/3>3m-4$, and \eqref{eq:product} holds at $a=4,10$ by Proposition~\ref{cor:k7pp} and induction.
Choosing three disjoint pairs of weight-one terms with sums in $3G$ first would increase this lower bound by one. Thus setting aside the less frequent class in each pair of opposite nonzero classes removes at most two weight-one terms. Take maximal disjoint triples within the four remaining classes. At most $2+4\cdot2=10$ terms remain, including those set aside, so at most two further groups suffice to leave six or fewer.
At $12$ we have $2Y_3\le Y_2+5\le13$, and at $30$ we have $Y_3\le20$ by \eqref{eq:Up}. Thus at least $4a-1-Y_3-2>4$ triples within the four classes give $h$, impossible by the exchange argument.

For $m=12$, \eqref{eq:sevenp}, \eqref{eq:triples7} and \eqref{eq:sevenXp} give
\[
 Y\le(Y+2)/2+(Y+2)/3\le10,\qquad T\le Y_2+Y_3-x_{21}\le5+4=9 .
\]
If $x_1<L=76$, then $x_1\ge74$, $x_7\ge21$, and $x_3\ge T-Y_2\ge1$ when $x_1=74$. To the weight-one terms add one of weight seven and, if needed, one of weight three. The total weight is at most $74+7+3=84$ and at least $75=H_*$ terms have order twelve modulo $K$, contradicting Theorem~\ref{thm:crit}.

Finally, let $m=2^\alpha\cdot3q$ with $\alpha\ge1$ and $q\ge5$ prime, $q\ne7$. At $m=30,60$, \eqref{eq:hsharp} with $(u,v)=(3,7),(4,11)$ and $b_7=28,b_{11}=56$ gives $H_*\le191,388$ and $L=193,389$, respectively. For $m>60$ use \eqref{eq:room} at $66,78$ and $R\ge m/3$ at $m\ge90$. Thus $d\ge18$ at $30$ and $d\ge31$ otherwise.
Put $b=d+1-\lceil d/7\rceil\le T$, $H=G[m]$. In $H$ compress the $x_7$ terms and the $\lfloor x_1/7\rfloor$ sums in \eqref{eq:seven} modulo $pH$ for $p=3,q$, retaining the original $X_{7p}$ terms. By Theorem~\ref{thm:square},
\begin{equation}\label{eq:sqproj}
 X_{7p}+\frac{3m-3+b-Y-(3p-3)}p\le3m/p-3,\qquad pX_{7p}\le Y-b.
\end{equation}
Let $\epsilon=\mathbf1_{m=30}$. Pairing all odd weights as in \eqref{eq:pairs7}, we obtain
\[
 Y_2\le9m-6-2\epsilon-N+\sum_{2\nmid w}r_w
 \le8-2\epsilon+x_{3q}+x_{21q}+\min\{3,x_{21}\}+x_{7q},
\]
since $r_1+r_3+r_q+r_7\le12$. By \eqref{eq:sevenp} and \eqref{eq:triples7}, $3Y_3\le Y+5-3\epsilon$ and $Y_q\le(Y+10)/5$, using $Y_q\le Y/11+18/7$ and $Y\ge b\ge16$ if $q\ge11$. From $Y\le Y_2+Y_3+Y_q-x_{3q}-x_{21q}$ and \eqref{eq:sqproj},
\begin{equation}\label{eq:couple7}
 \frac7{15}Y\le A+\min\{3,(Y-b)/3\}+(Y-b)/5,\qquad A=35/3-3\epsilon .
\end{equation}
The two bounds for the minimum give
\[
 8b-15A\le Y\le(15A+45-3b)/4,\qquad 35b\le75A+45.
\]
For $m>30$ this gives $27\le b\le26$. Hence $m=30$, $q=5$, $16\le b\le19$, $Y\le31$ and $d\le22$. If $d=22$, then $x_1=188$ and
$51\ge |S_5|\ge Y_5+\lceil(188-12)/5\rceil+(x_7-12)/5$, whence $5Y_5\le Y+7$.
Replacing $A$ by $A-3/5$ in \eqref{eq:couple7} gives $b\le18$, contrary to $b=19$. Thus $d\le21$ and
\[
 T-x_2\le Y_3+Y_5-x_{21}-x_{35}\le2(Y_3+Y_5)+6-Y\le Y/15+34/3<14.
\]
Since $d-T\le d-b\le2$, we have $x_1+x_2\ge195$, $x_1\ge189$ and $x_7=58+d-Y\ge2$.
Take all $x_1$ terms of weight one, $(191-x_1)_+$ of weight seven and complete to $193$ with terms of weight two. At least $191$ have order thirty modulo $K$ and the weight is at most $193+2\cdot6+2<210$, contrary to Theorem~\ref{thm:crit}.
\end{proof}

\begin{proposition}\label{prop:four}
$P(m,k)$ holds for all $m\ge1$ and $k\in\{8,9,10,12\}$.
\end{proposition}

\begin{proof}
Take $D=1$ and a least counterexample $m$. By Corollary~\ref{cor:reduce}, $m\ge2$ and $km$ is not a prime power. Put
\[
 \ell=\begin{cases}3&k=9,\\2&k=8,10,12,\end{cases}\quad
 m=\ell^aM,\quad\ell\nmid M,\quad Z=Z_{\ell^a},\quad R=Y-Z,\quad t=\omega(M),\quad \rho=\sum_{p\mid M}1/p.
\]
For $p\mid M$ and $h=p-1$, Lemma~\ref{lem:pass} with $b=\ell^a$ gives
\begin{equation}\label{eq:pass}
 pY_p\le Z+\beta_p,\qquad
 \beta_p=\begin{cases}
 (9/2+3a/2)h+a-1& k=8,\\
 (4+3a)h-1& k=9,\\
 (6+3a)h-\lfloor3h/5\rfloor+2a-1& k=10,\\
 (8+3a)h+2a-1& k=12.
 \end{cases}
\end{equation}
For $k=8$ use the successive powers of two, with losses $3h/2$ for each of the first three steps and $3h/2+1$ for each of the next $a$. For $k=9$ pass from $1$ to $3$ and from $3$ to $9$ at cost $2h$ each, then stop at $9,27,\ldots,3^{2+a}$. For $k=10,12$ write $k=2^jq$ with $q=5,3$, respectively. Use the lists $(2^i)_{i=0}^{j+a}$ and $(2^iq)_{i=0}^{j+a}$, passing also from $2^{j+a}$ to $2^{j+a}q$. The loss before the final stop is at most $3jh+2a(3h/2+1)+3h-\lfloor3h/q\rfloor$. Taking $b=1$ replaces $(Z,a)$ on the right of \eqref{eq:pass} by $(Y,0)$.

For $m=2,3$, Proposition~\ref{prop:m23} gives $e(m,k/p)=0$ for $p\mid k$. By \eqref{eq:Up} and \eqref{eq:pass},
\[
\begin{array}{c|rrrrrr}
(m,k)&(2,9)&(2,10)&(2,12)&(3,8)&(3,10)&(3,12)\\\hline
\sum_{p\mid n} X_p\le&7&5&6&8&17&10\\
x_1\ge&13&17&20&20&17&30\\
L&13&15&17&20&23&26
\end{array}
\]
Here $2X_3\le8,10$ at $(3,8),(3,10)$, respectively. For $(3,10)$, $4\nmid n$ gives $A_2\ge34-X_3-X_5\ge23$. Thus \eqref{eq:select} holds. Let $m\ge4$.

Since $w\mid k\ell^a$ exactly when $d(w)\mid\ell^a$, $Z\le\sum_{p\mid M}Y_p$. Thus $Z=0$ for $t=0$. For $1\le t\le3$ we have $\rho<1$, so \eqref{eq:pass} gives
\begin{equation}\label{eq:rhoZ}
 Z\le\frac{\sum_{p\mid M}\beta_p/p}{1-\rho}
 \le\frac{A(t-\rho)+B\rho}{1-\rho}
 \qquad\text{if }\beta_p\le A(p-1)+B.
\end{equation}
Take $A,B$ from \eqref{eq:pass}, using $(A,B)=(27/5+3a,2a-1/5)$ for $k=10$. Use $Z\le A+B/(p-1)$ for $t=1$. For $t=2,3$ the bound increases with $\rho$. Substitution of $\rho\le8/15,71/105$ for even $k$ and $\rho\le7/10,59/70$ for $k=9$, respectively, gives
\begin{equation}\label{eq:shortZ}
\begin{array}{c|ccc}
 k&t=1&t=2&t=3\\\hline
 8&4+2a&(91+41a)/7&31+13a\\
 9&3+3a&15+13a&50+42a\\
 10&5+4a&(118+82a)/7&39+26a\\
 12&7+4a&(168+82a)/7&56+26a
\end{array}
\end{equation}
Write $f(M)=\sum_{p\mid M}\tau(M_{p'})$. For $t\ge4$, \eqref{eq:Yp1} gives
\[
 Z\le3\tau(k\ell^a) f(M),\qquad
 f(M)/M\le\begin{cases}32/1155&\ell=2,\\32/770&\ell=3.\end{cases}
\]
Indeed $f(M)=t2^{t-1}$ for squarefree $M$. Raising an exponent multiplies $f(M)$ by at most $3/2$ and adjoining a prime to a squarefree product by $2(t+1)/t\le5/2$. Thus the maximum occurs at the first four admissible primes.
Combining this with \eqref{eq:shortZ} at $t=3$, where $M\ge105,70$ for $\ell=2,3$, respectively, yields for $t\ge3$
\begin{equation}\label{eq:largeZ}
 Z\le\begin{cases}m/3&k=8,\\3m/4&k=9,\\2m/5&k=10,\\4m/7&k=12.\end{cases}
\end{equation}
For $k=12$ and $a\ge1$ we have $Z\le m/2$, since $56+26a\le105\cdot2^{a-1}$ and $96\tau(12\cdot2^a)\le1155\cdot2^{a-1}$. Here and below the bounds linear in $a$ are compared with $\ell^a$ starting at the indicated minimum of $a$.

We verify \eqref{eq:select} using \eqref{eq:HL} and $\Delta\le1+m/32$. Unless specified, the excess in \eqref{eq:lines} vanishes by the cyclic or $p$-group case or by Propositions~\ref{prop:k2} and \ref{prop:m23}.

For $k=8,9$ take $b=\ell^a$ in \eqref{eq:lines}. The labels dividing $kb$ are just the powers of $\ell$ dividing $n$. Thus
\begin{equation}\label{eq:primeZ}
 x_1\ge km-Z-\left\lfloor\frac{Z-1}{\ell-1}\right\rfloor,\qquad
 A_\ell\ge km-Z-\left\lfloor\frac{Z-1}{\ell^2-1}\right\rfloor .
\end{equation}

For $k=8$, $L=7m-1+\Delta$, so $2Z\le m+2-\Delta$ suffices for $x_1\ge L$. This follows from \eqref{eq:largeZ} for $t\ge3$. For $t=1,2$ compare $8+4a,26+12a$, respectively, with $31m/32+1\le m+2-\Delta$, using $m\ge3\cdot2^a,15\cdot2^a$. For $t=1$ with $a<3$ and $t=2$ with $a<2$, the next admissible values beyond the table are $7,10,20$ and $33,42$, respectively. Using $\Delta=0$ there and \eqref{eq:shortZ}--\eqref{eq:primeZ} gives
\[
\begin{array}{c|rrrrrr}
 m&5&6&12&15&21&30\\\hline
 Z\le&4&6&8&13&13&18\\
 x_1\ge&33&37&81&95&143&205\\
 A_2\ge&35&41&86&105&151&217
\end{array}
\]
For the entry $105$, \eqref{eq:pass} gives $Z_3=Y_5\le(13+17)/5=6$, so $X_{4,3}\le30$ by \eqref{eq:lines} and $A_2\ge148-13-30$. This proves \eqref{eq:select} with $j=2$, since $z=0$ for odd $m$ and $H_*=35$ at $m=6$.

For $k=9$, if $Z\le5m/4$, then
\[
 x_1\ge57m/8\ge\max\{H_*,(3L-n)/2\},\qquad A_3\ge243m/32\ge L .
\]
By \eqref{eq:largeZ} it remains to treat $t=1,2$. Compare $3+3a,15+13a$ with $5m/4$ using $m\ge\max\{4,2\cdot3^a\},10\cdot3^a$, respectively. Only $m=10$ remains. Here \eqref{eq:pass} and \eqref{eq:lines} yield
\[
 Z\le15,\quad Y_2\le9,\quad Z_2=Y_5\le6,\quad X_{3,2}\le21,\quad A_2\ge108-6-21=81,\quad x_1\ge81-9=72 .
\]
Thus \eqref{eq:select} holds.

For $k=10$ we have $L=8m-1+\Delta$. Take $b=2^a$ in \eqref{eq:lines}, and put $u=\lfloor(Z-1)/4\rfloor$ and $s=2(m/b)e(b,5)$. Then
\[
 X_{2,b}\le2m-2+Z+s,\qquad X_{5,b}\le2m-1+a+u .
\]
We have $s=0$ for $a\le1$. Since $e(2,5)=0$ and \eqref{eq:rec2} increases the bound by at most $3/2$ at each doubling, integrality gives $e(2^a,5)\le a-1$ for $a\ge1$. Thus $s\le m/2$. Among labels dividing $10b$ every label exceeding two is divisible by five or by four. The latter terms are counted by $R=Y-Z$. Therefore
\begin{align}
 x_1&\ge8m+1-a-2Z-u-s,\label{eq:tenfirst}\\
 A_2-z&\ge10m-1-a-Z-u-R-z\ge10m-3-a-2Z-u,\label{eq:tensecond}
\end{align}
where $R+z\le Z+2$ by \eqref{eq:twolevels}.

For $m=4$, \eqref{eq:tenfirst}--\eqref{eq:tensecond} with $(Z,a,u)=(0,2,-1)$ give $x_1\ge30$ and $A_2-z\ge36>L=31$.
For $m\ge8$, using $u\le Z/4$ and $\Delta\le1+m/32$, it suffices for $x_1\ge2L-n$, $A_2-z\ge L$ that
\begin{equation}\label{eq:tentest}
 \tfrac94 Z+a\le
 \begin{cases}31m/16-3&a\le1,\\23m/16+1&a\ge2.\end{cases}
\end{equation}
For $t=0$ use $Z=0$. For $t\ge3$ use $Z\le2m/5$ and $a\le m/2$. At $(t,a)=(1,0)$, $R=z=0$, $Z\le5$, whence $x_1\ge8m-10$ and $A_2\ge10m-7$ for $m\ge5$.
For $t=1,2$, \eqref{eq:tentest} holds from $a=4,3$, respectively, by \eqref{eq:shortZ} and $m\ge3\cdot2^a,15\cdot2^a$. For smaller $a$ we have
\[
\begin{array}{c|ccc|ccc}
(t,a)&(1,1)&(1,2)&(1,3)&(2,0)&(2,1)&(2,2)\\\hline
 Z\le&9&13&17&16&28&40\\
 \text{sufficient }m\ge&14&28&40&21&42&84\\
 \text{remaining }m&6,10&12,20&24&15&30&60
\end{array}
\]
By \eqref{eq:pass} with $(Y,0)$ in place of $(Z,a)$,
\begin{equation}\label{eq:tenodd}
 3Y_3\le Z+R+10\quad(3\mid M),\qquad 5Y_5\le Z+R+21\quad(5\mid M).
\end{equation}
By \eqref{eq:twolevels}, $R+z\le Y_2+z\le5,8$ for $m\in\{10,20\},\{6,12,24\}$, respectively. Thus $Z=Y_5\le6$ in the former case and $Z=Y_3\le9$ in the latter. This gives \eqref{eq:tentest} for $m=20,24$ and $(x_1,A_2-z)\ge(67,86)$ for $m=10$.

For $m=12$, $A_2-z\ge120-3-9-2-8=98\ge L$. We have $s\le6$, so $Z\le8$ implies $x_1\ge72>2L-n$. If $Z=9$, then $R=8$ by \eqref{eq:tenodd}. Apply Lemma~\ref{lem:proj} with $(v,r)=(2,2)$ and then \eqref{eq:reduce} with divisor $3$ in $C_6\oplus C_{30}$. The resulting bound uses $e(2,5)=0$. For the labels dividing $40$, the pairs $(q_{uw},h_{uw})$ are $(1,5)$ at $1,5$, $(2,3)$ at $2,10$ and $(4,0)$ at multiples of four. Thus
\[
 N-Z+X_{2,4}+2R\le14m-12+2\cdot5+4\cdot3,
\]
so $X_{2,4}\le29$. As $X_{5,4}\le27$, we have $x_1\ge142-9-29-27=77$.

For $m=15,30,60$, summing \eqref{eq:tenodd} after division by $3,5$ gives
\[
 7Z\le113+8R,\quad R+z\le0,14,14,\quad Z\le16,28,32,
\]
respectively, using \eqref{eq:shortZ} at $30$. Thus \eqref{eq:tentest} holds at $60$ and $(x_1,A_2-z)\ge(178,250)$ at $30$. At $15$, $Z_3=Y_5\le7$ and \eqref{eq:lines} gives $X_{2,3}\le37$, $X_{5,1}\le32$, so $A_2\ge178-16-32=130$ and $x_1\ge130-37=93$.

For $(m,k)=(6,10)$ we have $N=70$, $L=47$, $H_*=35$, $Z=Y_3\le9$ and $Y_2+z\le8$. Here $X_{2,2}\le10+Z$ and $X_{5,2}\le14$, so $A_2-z\ge70-9-14-8=39$. We give the remaining three estimates directly. Put $V=X_5-x_{20}$ and $W=Y_2=x_4+x_{12}+x_{20}$.

In $3G$ use the labels $1,5$ separately, or pass from $1$ to $2$ before stopping at $2$ and $5$. The losses are at most $12$ and $3+6+6=15$, respectively. Since $3(12\cdot2-3)=63$, we obtain
\begin{equation}\label{eq:sixthree}
 x_1+x_5+3Z\le75,\qquad A_2+x_5+3Z\le78.
\end{equation}
Project with $(v,r)=(1,5)$ and apply \eqref{eq:reduce} with divisor $2$ in $C_6\oplus C_{12}$. Each of the labels $1,2,3,6$ costs at most four, and among the multiples of five only label $20$ is excluded by the divisor $2$. The terms counted by $V$ are single terms. Using $5(4\cdot6-3)=105$, we get
\begin{equation}\label{eq:sixfive}
 x_1+x_6+5V\le113,\qquad A_2+x_3+5V\le117.
\end{equation}
Keep the terms in $2G$ singly. At each of the five labels $1,2,3,5,10$, pairing the other terms as in Lemma~\ref{lem:twolevels} leaves at most two terms. Thus
\begin{equation}\label{eq:sixtwo}
 A_2+x_3+x_5+x_{10}+2W\le66+10=76 .
\end{equation}
Finally project with $(v,r)=(1,2)$ and denote the counts in $C_6\oplus C_{30}$ by $t_w$. We have $t_w\ge x_{2w}$, and $2t_w\ge2x_{2w}+x_w-1$ for odd $w$. Applying \eqref{eq:proj} there with $(v,r)=(2,1)$ gives $2(t_2+t_6+t_{10})+\sum_{w\in\{1,3,5\}}(t_w-3)_+\le36$ since $e(3,5)=0$. Hence
\[J=4W+2(x_2+x_6+x_{10})+x_1+x_3+x_5\le72+3\cdot7=93.\]
Add $2J$ to the first bounds in \eqref{eq:sixthree} and \eqref{eq:sixfive}. Next add $2J$ to twice the second bound in \eqref{eq:sixthree}, the second in \eqref{eq:sixfive} and \eqref{eq:sixtwo}. This gives
\[
\begin{aligned}
8N-4A_3+x_3+x_{10}+3x_{12}&\le75+113+186=374,& A_3&\ge47,\\
10N-2(A_1+A_2)+6x_{12}+x_{15}+x_{30}&\le156+117+76+186=535,& A_1+A_2&\ge83.
\end{aligned}
\]
If $A_2\le49$, then $x_1\ge34$. Otherwise $x_5+3Z\le28$ by \eqref{eq:sixthree}, whence $x_5+2Z\le26$ for $Z\ge2$, and also for $Z\le1$ since $x_5\le14$. Thus $x_1=N-Z-X_{2,2}-x_5\ge34$ in this case too. We have proved \eqref{eq:select} with $j=3$.

For $k=12$ we have $L=9m-1+\Delta$. We use \eqref{eq:select} with $j=3$. Let $y=Y+z$. Taking $b=1$ in \eqref{eq:lines} and subtracting from $N-y$ the bounds for $X_{2,1}+X_{3,1}$, $X_{4,1}+X_{3,1}$ and $X_{2,1}$, respectively, gives
\[
 x_1\ge10m+(1-5y)/2,\qquad
 A_2-z\ge10m-(1+11y)/6,\qquad A_3\ge12m-2y .
\]
Thus it suffices that $y\le9m/8$. Indeed $x_1+A_2\ge20m+(1-13y)/3\ge15m+m/8$, and the other comparisons follow from \eqref{eq:H} and \eqref{eq:HL}. We shall also use
\begin{equation}\label{eq:twelveZ}
 y\le2Z+4,\qquad y\le Z+4T_2-4,
\end{equation}
by \eqref{eq:twolevels}. If $a=0$ then $y=Z$.

For $t=0$ use $Z=0$ and $m\ge4$. For $t\ge3$ use \eqref{eq:largeZ} if $a=0$, and $Z\le m/2$ if $a\ge1$, when $m\ge210$.

For $a=0$ and $t=1,2$ use $Z\le7,24$ for $m\ge7,22$, respectively. At $m=21$ use $\rho=10/21$ in \eqref{eq:rhoZ} to get $Z\le22$. At $m=5$, keep the $Z$ terms in $5G$ and use only the labels $1,3$, passing from $1$ to $3$ at loss $8$ before the stop at $3$. As in Lemma~\ref{lem:pass},
\[
 14m-2-Z-(2m-2+Z)\le x_1+x_3\le14m-15+8+12-5Z,\qquad Z\le5 .
\]
This leaves $m=15$.

Let $a\ge2$ and $t=1$, with $p$ the odd prime divisor of $m$. By \eqref{eq:pass} with $Y$ and \eqref{eq:twolevels},
\[
 (p-1)Z\le R+8(p-1)-1,\qquad R\le Z+4.
\]
Thus $Z\le19$ for $p=3$ and $Z\le11$ for $p\ge5$. By \eqref{eq:twelveZ} it remains to consider $12,24,36$ for $p=3$ and $20$ for $p\ge5$. For $m=24,36,20$ the bounds $R+z\le4T_2-4$ are $8,12,12$, respectively. The first displayed inequality now gives $Z\le11,13,10$, respectively, so $y\le9m/8$. This leaves $m=12$.

Let $a\ge2$ and $t=2$. By \eqref{eq:shortZ}, $Z\le24+12a$. For $a\ge3$ we have $52+24a\le9\cdot15\cdot2^a/8\le9m/8$. For $a=2$, $Z\le47$ and $2Z+4\le98$, which suffices except for $m=60,84$. In both cases $T_2=6$ and $y\le47+20=67$.

Suppose $a=1$ and $t=1,2$. Taking $b=2$ in \eqref{eq:lines} for the labels dividing $24$ gives
\[
 X_{2,2}\le2m-2+Z,\qquad X_{3,2}\le2m+1+u,\qquad X_{4,2}\le2m-1+v,
 \qquad u=\lfloor(Z-1)/2\rfloor,\quad v=\lfloor(Z-1)/3\rfloor .
\]
Consequently
\[x_1\ge10m-1-2Z-u,\qquad A_2\ge10m-2-Z-u-v,\qquad A_3\ge12m-2Z.\]
For $Z\le5m/6$ use $A_2\ge x_1$. Since $Z\le11,35$ for $t=1,2$, respectively, this suffices for $m\ge14,42$. At $m=10,30$ substitution gives
\[
 (x_1,A_2,A_3)\ge(72,79,98),\ (212,235,290),\quad x_1+A_2\ge151,447,
\]
respectively. Both yield \eqref{eq:select}, leaving $m=6$.

For $m=6,12,15$ write $y_3=Z_3$. The only odd labels dividing $36$ are $1,3,9$. By \eqref{eq:lines} with $b=3$,
\[
 X_{2,3}\le2m-1+y_3,\qquad X_{3,3}\le2m+\lfloor(y_3-1)/2\rfloor .
\]
It follows that
\[
 x_1+x_3\ge12m-1-2y_3-Y_3,\qquad x_1\ge10m-1-2y_3-\lfloor(y_3-1)/2\rfloor .
\]
For $m=12$ we have $y_3=Y_2\le8$ and $2Y_3\le y_3+15$ by \eqref{eq:pass} with $Y$, so $Y_3\le11$. For $m=15$ we have $Y=Z\le24$, whence $y_3=Y_5\le11$ and $Y_3\le13$. Thus $(x_1,A_3)\ge(100,116)$ and $(122,144)$, respectively, and in both cases $2x_1\ge3L-n$.

Finally let $m=6$. Here $y_3=Y_2\le8$ and $Z=Y_3$. Among the labels dividing $36$, the odd label $9$ is counted by $Y_3$. To bound $Z$, apply \eqref{eq:proj} with $(v,r)=(3,3)$, using $e(2,4)=0$. Keep all multiples of nine and the labels $1,3$. This gives
\[
 x_1+3x_3+9Z\le18m-27+12+3\cdot6=111.
\]
As $x_1+x_3\ge55-Z$, we have $8Z\le56$ and $Z\le7$. Since $X_{2,2}\le10+Z$, $X_{3,2}\le13+\lfloor(Z-1)/2\rfloor$ and $X_{4,2}\le11+\lfloor(Z-1)/3\rfloor$, we obtain $x_1\ge42$, $A_2\ge46$ and $A_3\ge58$. Hence $x_1\ge H_*$ and $x_1+A_2\ge88>3L-n$.

Thus \eqref{eq:select} holds in all cases. By Theorem~\ref{thm:crit}, $|S|=n+2m-3<N$, a contradiction.
\end{proof}

\section{The ratios \texorpdfstring{$11$ and $k\ge13$}{11 and at least 13}}\label{sec:proofs}
We first bound the excess for the remaining ratios.
\begin{lemma}\label{lem:smallbound}
For $2\le j\le7$ and $b\ge1$ we have $e(b,j)\le(\tau(j)-1)b$.
\end{lemma}
\begin{proof}
Put $F(b)=e(b,j)/(\tau(j)-1)$. By the cyclic case and Proposition~\ref{prop:m23}, $F(1)=F(2)=F(3)=0$.
Suppose that $b>3$ is least with $F(b)>b$.
For an extremal sequence put $y=Y/(\tau(j)-1)$ and $y_p=Y_p/(\tau(j)-1)$.
Since $(1+\nu_p(j))\tau((jb)_{p'})-1\le(\tau(j)-1)(2\tau(b_{p'})-1)$, \eqref{eq:Yp1} and \eqref{eq:Yp2} give
\[
 y_p\le3(2\tau(b_{p'})-1)+\frac{pF(b/p)-b}{p-1}\le3(2\tau(b_{p'})-1),
 \qquad y_p\le y/p+3(1-1/p).
\]
Hence, with $r=\omega(b)$ and $\rho=\sum_{p\mid b}1/p$,
\[
 b<y\le\sum_{p\mid b}y_p\le c(b)=3\sum_{p\mid b}(2\tau(b_{p'})-1),\qquad (1-\rho)y\le3(r-\rho).
\]
Raising an exponent at most doubles $c(b)$. For $r=1$ we have $c(b)=3$, and for $r\ge4$ the squarefree value $3r(2^r-1)$ is at most the product of the first $r$ primes, starting with $180<210$.

For $r=2$, $b<3+3/(1-\rho)$ leaves $6,10,12,18$, since $\rho\le7/10$ outside the pair $2,3$. From \eqref{eq:rec2}, $F(p)\le3(1-1/p)$ and $F(p^2)\le3(1-1/p)$ for $p=2,3$. Thus
\[
 F(6)\le7/2,\quad F(10)\le63/10,\quad F(12)\le7/2+7/2+3/2,\quad F(18)\le7/2+2+7/2 .
\]
If $r=3$, the values of $c(b)$ at $\Omega(b)=3,4$ are $63,87$, and at $\Omega(b)=5$ the two exponent patterns give $111,117$, both below $120$.
Thus $b=2^a\cdot3q$ with $a=1,2$ and $q=5,7$. Since $1/3+1/q\le8/15$, the estimates for $y_3,y_q$ give $7y\le15y_2+66$. Now
\[
 y_2\le21,\qquad F(3q)\le3(2-1/3-1/q)+3(1-1/q)<8
\]
by \eqref{eq:rec2}, so $y_2\le21+2F(3q)-b\le7$ for $a=1$. Hence $y<30,60$ for $a=1,2$, respectively, a contradiction.
\end{proof}

\begin{proposition}\label{prop:select}
Let $m\ge2$, let $k=11$ or $k\ge13$, and let $n=km$ and $G=C_m\oplus C_n$.
Suppose that $P(b,j)$ holds whenever $jb^2<km^2$ and either $j=11$ or $j\ge13$.
Let $S$ be a sequence of length $n+2m-3$ over $G$ without a tiny zero-sum subsequence.
Then $S$ has a subsequence $F$ of length $L$ and weight at most $n$ such that at least $H_*$ of its terms have order $m$ modulo $mG$, where $L$ and $H_*$ are as in \eqref{eq:lengths}.
\end{proposition}

\begin{proof}
Take $D=0$. For $jb^2<km^2$ we have $e(b,j)=0$ when $j=1$ or $j\ge7$, by Theorem~\ref{thm:square}, Propositions~\ref{prop:seven} and \ref{prop:four}, and the hypothesis. In particular $P(d,k)$ holds for every proper divisor $d$ of $m$.

Let $c=\omega(k)$, $T=\tau(k)$, $J=\sum_{p\mid k}\tau(k_{p'})$ and
\[B=\sum_{p\mid k}T_p+3\sum_{\substack{p\mid n\\p\nmid k}}T_p-3(\omega(n)-1),\qquad E=\sum_{\substack{p\mid k\\2\le k/p\le6}}\frac p{p-1}(\tau(k/p)-1).\]
Since $D=0$, \eqref{eq:x1} and \eqref{eq:Up} together with Lemma~\ref{lem:smallbound} give
\[x_1\ge(k+2-2c)m-B-Em.\]
Let $q,q'$ be the least two primes not dividing $k$.
Then
\begin{equation}\label{eq:Cm}
\frac Bm\le X=\max\left\{\frac{3J}4,\ \frac{2J+3T-3c}q,\ \frac{4J+12T-3(c+1)}{qq'}\right\}.
\end{equation}
Let $r$ count the primes dividing $m$ but not $k$. For $r=0$ we have $B/m\le J(3/2)^{\Omega(m)}/2^{\Omega(m)}$. For $r>0$ first take $m$ to be the product of these $r$ primes. Then
\[
 B=B_0-d,\qquad B_0=2^r(J+3rT/2)\ge2d,\qquad d=3(c+r-1).
\]
Here $T\ge2^c$. Increasing an exponent of $m$ at a prime dividing $km$ replaces $B$ by at most $3B_0/2-d\le2B$. For $r\ge2$, adjoining the next admissible prime gives at most $3B_0-d\le5B$, and this prime is at least five. This proves \eqref{eq:Cm} by taking the smallest admissible primes.

For $k\ge13$, \eqref{eq:HL} gives $x_1\ge L$ whenever
\begin{equation}\label{eq:XE}
 X+E\le k/2-2c-33/32 .
\end{equation}
For $16\le k\le60$ except $18,20,21,28,30$, substitution in \eqref{eq:Cm} gives the following bounds. Here $p,q_0$ are primes. Each pair suffices in \eqref{eq:XE} at the least $k$ indicated.
\[
\begin{array}{c|cc@{\qquad}c|cc}
 k& X\le&E\le& k& X\le&E\le\\\hline
 p\ge17&11/3&0&24&6&0\\
 16,32&14/3,\ 17/3&0&36,48,54&8&0\\
 25,49&17/3&5/4&40,44,50,52,56&10&5/2\\
 27&11/2&0&45&11&0\\
 2p,\ p\ge11&14/3&11/10&42&9&7/2\\
 3p,\ p\ge11&7&11/10&60&12&0\\
 pq_0,\ 5\le p<q_0&55/6&7/6&&&
\end{array}
\]
Now let $k\ge61$. Each prime contributing to $E$ satisfies $p\ge k/6>10$, so at most one occurs and $E\le33/10$.

Let $f(2)=4/9$ and $f(p)=p/4$ for odd primes $p$.
Then
\[\frac k{T^2}=\prod_{p\mid k}\frac{p^{\nu_p(k)}}{(\nu_p(k)+1)^2}\ge\prod_{p\mid k}f(p),\]
since $p^a/(a+1)^2$ is minimal for $a=2$ if $p=2$ and for $a=1$ if $p>2$.
For $c\le3$, \eqref{eq:Cm} and $J\le cT/2$ give $X/T\le C_0$, $k/T^2\ge A_c$ with
\[
\begin{array}{c|c|ccc}
 &C_0&A_1&A_2&A_3\\\hline
 2\nmid k,\ 3\mid k&(c+3)/2&3/4&15/16&105/64\\
 \gcd(k,6)=1&2+c/3&5/4&35/16&385/64\\
 2\mid k,\ 3\nmid k&1+c/3&4/9&5/9&35/36\\
 6\mid k&c/2&\text{--}&1/3&5/12
\end{array}
\]
In the four rows $(q,q')\ge(2,5),(2,3),(3,5),(5,7)$, respectively. Thus $C_0^2/A_c\le20/3$, and
\[
 X+2c+E+33/32\le\sqrt{20k/3}+6+33/10+33/32\le k/2\qquad(k\ge61).
\]
For $c\ge4$ use
\[
 X/T\le2+c/2,\qquad k/T\ge(210/16)(11/2)^{c-4},\qquad k\ge210\cdot11^{c-4}.
\]
These give \eqref{eq:XE} at $c=4$ and the bounds improve as $c$ increases.

For $k=18,20,28,30$ let $r$ be as in the proof of \eqref{eq:Cm}. Write $m=u\prod_{i=1}^r p_i^{b_i}$ where every prime divisor of $u$ divides $k$ and $p_i\nmid k$. Put $D_u=\tau(ku)$ and $J_u=\sum_{p\mid k}\tau((ku)_{p'})$. Then
\begin{equation}\label{eq:oneoutside}
 B=J_u-3(c-1)\quad(r=0),\qquad B=(b_1+1)J_u+3D_u-3c\quad(r=1).
\end{equation}
For $r\ge2$ use the last term in \eqref{eq:Cm}. As in its proof, increasing an exponent cannot increase $B/m$. For $r=0$ this holds after choosing a first prime since then $J_u\ge6(c-1)$ for these four ratios.

For $k=20,28,30$ let $g=5,7,5$, respectively. In each case $g\parallel k$ and only $k/g$ can contribute to $E$.
If $g\mid m$, then $X_{g^2}=Y_g\le6T_g-3$ by \eqref{eq:Yp1} and $T_g/m\le\tau(k_{g'})/g$.
Thus \eqref{eq:x1} and \eqref{eq:Up} give
\[
 \frac{x_1}m\ge k+2-2c-E-\frac Bm,\qquad
 \frac{x_1+x_g}m\ge k+4-2c-\frac Bm-\frac{5\tau(k_{g'})}g .
\]
For $g\nmid m$ the last term can be omitted since $X_{g^2}=0$ and $T_g\ge3$.
Except for $(k,m)=(20,3),(20,6)$ we use the following bounds.
\[
\begin{array}{c|c|c|ccc|cc}
 k&g&E&\multicolumn{3}{c|}{\text{upper bounds for } B/m}&
 \multicolumn{2}{c}{\text{lower bounds}}\\
 &&&r=0&r=1&r\ge2&x_1/m&(x_1+x_g)/m\\\hline
20&5&5/2&15/4&19/6&83/21&23/2&13+1/21\\
28&7&7/3&15/4&22/3&83/15&16&18\\
30&5&15/4&5&39/7&132/77&16&18+3/7
\end{array}
\]
For $k=30$, $r=0$, start in \eqref{eq:oneoutside} with $m=2,3,5$, where $B=10$. For $k=20$, $r=1$ and $p_1=3$, start with $m=9,12,15$, giving $B=27,38,33$, respectively.
All other entries follow directly from \eqref{eq:Cm}. These bounds imply \eqref{eq:xg} by \eqref{eq:HL}.
For $k=20$, $m=3,6$ take $g=3$. Since $9\nmid n$, $B=22,30$ and $e(m,4)\le0,12$, respectively, \eqref{eq:Up} gives $(x_1,x_1+x_3)\ge(32,47),(63,84)$, respectively.

For $k=18$ use \eqref{eq:lines} with $b=m$ and $r=9$ to bound $X_9$. Together with \eqref{eq:Up} this gives
\[
 x_1\ge16m-B-\tfrac32 e(m,6),\qquad
 x_1+x_3\ge16m-B-\tfrac98e(m,2).
\]
By Lemma~\ref{lem:smallbound}, $B/m\le12/5$ suffices in \eqref{eq:xg} for $g=3$.
For $r=0$ start with $m=2,3$, giving $B=3$. For $r\ge2$ use $83/35$ in \eqref{eq:Cm}.
For $r=1$ and $p_1\ge11$ use $22/11$. For $p_1=5,7$, apart from $m=5,7,10$, the minimal choices of $m$ up to replacing $7$ by $5$ are $14,15,20,25$, giving $B=33,30,44,27$, respectively.

For $m=5,7$, \eqref{eq:rec2} gives $e(m,6)\le7$. Since $B=22$, $T_2=6$ and $4\nmid n$, we obtain $x_1\ge16m-32$ and $x_1+x_2\ge18m-29$. Apply \eqref{eq:xg} with $g=2$.
For $m=10$, $B=33$ and \eqref{eq:rec2} gives $e(10,6)\le\lfloor9(1/2+4/5)+7\rfloor=18$ and $e(10,2)\le3$, using $e(5,2)=0$. Thus $x_1\ge100$ and $x_1+x_3\ge124>L$.

For $k\in\{11,13\}$, \eqref{eq:lines} with $b=1$ and $r=k$ gives $x_1\ge km-1-Y-\lfloor Y/(k-1)\rfloor$.
As $L\le(k-5/2)m-1+\Delta$, it suffices that $11Y/10\le5m/2-\Delta$.
With $t=\omega(m)$ and $\rho=\sum_{p\mid m}1/p$, \eqref{eq:Yp1}--\eqref{eq:Yp2} give
\[
 Y\le\begin{cases}
  3(t-\rho)/(1-\rho) & (t\le2),\\
  6f(m)-3t & (t\ge3).
 \end{cases}
\]
For $t=1,2$ we get $Y\le3,21$, respectively. As in \eqref{eq:largeZ}, $f(m)/m\le2/7$ for $t\ge3$ except at $30$, since the next squarefree product is $42$ and increasing one exponent in $30$ gives at most $16/60$. At $30$ use $Y\le63$. These bounds suffice except at $m=6$.
Here \eqref{eq:Yp1} gives $Y_2,Y_3\le9$. Since $Z_2=Y_3$, \eqref{eq:lines} with $b=2$ yields $A_2\ge km-2-Z_2-\lfloor Z_2/(k-1)\rfloor\ge km-11$ and $x_1\ge A_2-Y_2\ge km-20$.
These imply \eqref{eq:select} with $j=2$.

For $k=14$ put $m=2^aM$ with $M$ odd, $b=2^a$, $Z=Z_b$, $t=\omega(M)$ and $R=Y-Z$. In \eqref{eq:shortpass} use the two lists following \eqref{eq:pass} for $k=10$, replacing five by seven. Thus $E_p-3(p-1)\le(6+3a)(p-1)+2a$. Formula \eqref{eq:rhoZ} with $A=6+3a$ and $B=2a$ gives
\[
 Z\le6+4a\quad(t=1),\qquad Z\le(132+82a)/7\quad(t=2),\qquad Z\le m/2\quad(t\ge3).
\]
For the last bound use $Z\le44+26a$ at $t=3$, and $Z\le3(4+2a)f(M)$ for $t\ge4$, as in \eqref{eq:largeZ}. Since $e(b,7)=e(b,2)=0$ by Proposition~\ref{cor:k7pp} and Proposition~\ref{prop:k2}, \eqref{eq:lines} gives
\[
 x_1\ge12m-1-a-2Z-\lfloor Z/6\rfloor,\quad
 A_2-z\ge14m-2-a-Z-\lfloor Z/6\rfloor-R-z .
\]
Since $R+z\le Z+3$, \eqref{eq:select} with $j=2$ follows if $13Z/6+a+5\le127m/32$. For $t=0$ or $t\ge3$ use $a\le m/2$ and, in the latter case, $m\ge105$. For $t=2$ use $m\ge15\cdot2^a$. For $t=1$ use $m\ge3\cdot2^a$ if $a\ge2$, and $m\ge5,10$ for $a=0,1$, respectively. For the remaining $m=3,6$, respectively, we get
\[
 R+z\le0,9,\qquad (x_1,A_2-z)\ge(22,33),(49,61)
\]
by \eqref{eq:twolevels}.

For $k=3q$ with $q\in\{5,7\}$, write $m=3^aM$ with $3\nmid M$, $b=3^a$, $Z=Z_b$ and $t=\omega(M)$. In \eqref{eq:shortpass} pass from $1$ to $3$ and from $q$ to $3q$, then from $3$ to $3q$. Stop at $3q$ and the $2a$ other labels. This gives
\[
 E_p-3(p-1)\le(7+6a)(p-1).
\]
With $b=1$ it also gives $3Y_3\le Y+14$ when $3\mid m$, so $2Y_3\le Z+14$ since $Y\le Z+Y_3$. For $a=0$ we have $Y_3=0$.

Put $s=3(m/b)(a-1)_+$. By \eqref{eq:rec2} and $e(3,q)=0$, we have $3(m/b)e(b,q)/2\le s\le m/3$. Also $e(b,3)=0$. Apply \eqref{eq:lines} with $r=3,q$. Since the powers of three larger than three are counted by $Y_3$, we obtain
\begin{align*}
 x_1&\ge(k-2)m-1-a-Z-\lfloor Z/2\rfloor-\lfloor Z/4\rfloor-s,\\
 x_1+x_3&\ge km-2-a-Z-\lfloor Z/4\rfloor-Y_3 .
\end{align*}
Thus $7Z/4+a+9\le17m/4$ implies \eqref{eq:xg} for $g=3$. Indeed the two lower bounds are then at least $(k-2-17/4-1/3)m+8$ and $(k-17/4)m$, respectively, sufficient by \eqref{eq:HL} already at $k=15$.

For $t=0$ use $Z=0$. By \eqref{eq:rhoZ} with $(A,B)=(7+6a,0)$ and the argument for \eqref{eq:largeZ},
\[
\begin{array}{c|cccc}
t&1&2&3&\ge4\\\hline
 Z\le&A&13A/3&151A/11&3(4+2a)f(M)\le m/2\\
 m\ge&2\cdot3^a&10\cdot3^a&70\cdot3^a&770\cdot3^a
\end{array}
\]
This suffices for $a\ge2,1,0,0$, respectively. For $t=1$, $a=0,1$ use $m\ge5,12$, respectively. For $t=2$, $a=0$ use $m\ge15$, or $\rho=9/14$ at $m=14$ giving $Z\le26$.

For $m=2,4,6,10$, \eqref{eq:Up} and \eqref{eq:lines} give the following bounds at $k=15$. For $k=21$ add $6m$ to both lower bounds and $3m$ to $L$.
\[
\begin{array}{c|l|rrr}
m&\text{estimates}& x_1\ge&A_2\ge&L\\\hline
2&(U_2,U_3,U_q)\le(9,5,5)&12&21&19\\
4&Z\le7&40&40&40\\
6&(U_2,U_3,U_q)\le(15,17,18)&49&64&61\\
10&Z_2\le11,\ X_{3,2}\le26,\ X_{q,2}\le23&77&107&103
\end{array}
\]
Here $4\nmid n$ at $m=2,6$ and $e(6,3),e(6,q)\le3$ by \eqref{eq:rec2}. At $m=10$ use $Y=Z\le30$ and $Z_2=Y_5\le(30+28)/5$. Thus \eqref{eq:select} holds with $j=2$.

In all cases \eqref{eq:select} or \eqref{eq:xg} gives the required subsequence.
\end{proof}

\section{Proofs of the main results}\label{sec:main}
\begin{proof}[Proof of Theorem~\ref{thm:square}]
By Property C it suffices to prove that all terms of a sequence $S$ of length $3n-3$ over $G=C_n^2$ without a tiny zero-sum subsequence have order $n$. Indeed, deleting any term of a counterexample of length $3n-2$ would then give the same conclusion for all its terms, contrary to \eqref{eq:DES}.

Take $n$ minimal and write $T$ for the subsequence of terms of order $n$. Put
\[
 x_d=\sum_{g\in G:\,w_g=d}\mathsf v_g(S),\quad w_d=\sum_{d\mid j}x_j,\quad
 w=|S|-|T|>0,\quad v_p=\lfloor w/p\rfloor\quad(p\mid n),
\]
where $w_d=0$ if $d\nmid n$. Since $0\nmid S$, $n$ is composite. For $a=n/p$ retain the $w_p$ terms in $pG$ and compress $(3(a-1)-v_p)_+$ blocks of $T$. For $d>1$, $p\nmid d$, group the terms of label $d$ separately in $dG/pdG\cong C_p^2$. By \eqref{eq:DES} at most $3p-3$ remain, and each block of at most $p$ terms gives a sum in $pdG$ of weight at most $pd$ before compression. By Lemma~\ref{lem:compress} and minimality,
\begin{equation}\label{eq:wp}
 w_p+\sum_{\substack{d\mid n,\ d>1\\p\nmid d}}
 \left(\left\lceil\frac{x_d-3(p-1)}p\right\rceil\right)_+\le v_p,
 \qquad w\le\sum_{p\mid n}w_p\le w\sum_{p\mid n}\frac1p .
\end{equation}
Thus $k=\omega(n)\ge3$. For primes $p,r\mid n$, possibly equal, we have
\begin{equation}\label{eq:wpr}
 r w_{pr}\le v_p-x_p .
\end{equation}
For $pr\nmid n$ this follows from $x_p\le w_p$. Otherwise project the sums of the blocks of $T$ and the $x_p$ terms of label $p$ modulo $prG$ in $pG$. Retaining the $w_{pr}$ terms in $prG$ gives
\[
 3(a-1)-v_p+x_p\le r\bigl(3(n/(pr)-1)-w_{pr}\bigr)+3(r-1).
\]

First suppose $k\ge6$. Let $p_1<\cdots<p_k$ be the prime divisors of $n$, $s=k-2$, $D=\prod_{i\le s}p_i^{\nu_{p_i}(n)}$ and $Y=\sum_{d\mid n,\,d\nmid D}x_d$. Since $p_{s+1}\ge2s+3$, \eqref{eq:wp} gives
\[
\begin{aligned}
 Y&\le w_{p_{s+1}}+w_{p_k}\le 2w/(2s+3),\\
 (p-1)w_p&\le\sum_{d>1,\ p\nmid d}\min\{x_d,3(p-1)\}
 \le3(p-1)(\tau(D)/2-1)+Y\qquad(p\mid D),\\
 w&\le Y+\sum_{p\mid D}w_p
 \le3s(\tau(D)/2-1)+\frac{s+8}{2(2s+3)}w\le\frac25D+\frac6{11}w.
\end{aligned}
\]
Here $1+\sum_{p\mid D}1/(p-1)\le(s+8)/4$ by comparison with $2,3,5,7$. The ratio $3s(\tau(D)/2-1)/D$ is maximized at $D=210$, since increasing an exponent at most doubles $\tau(D)/2-1$ and adjoining another prime decreases the ratio.
Hence $w<D$. Also $n/D\ge143$ and $n/D\ge(2k-1)(2k+1)>4p_1^2$ by $1\le\sum 1/p<k/p_1$. Lemma~\ref{lem:lift} yields three elements with
$\sum_i(n-1-\mathsf v_{g_i}(T))\le2w<n/2$. Lemma~\ref{lem:completion} applied to $S$ gives $w=0$, a contradiction.

It remains to consider $3\le k\le5$. By \eqref{eq:wp}, $2\mid n$ since the first five odd primes have reciprocal sum less than one. Here $\sum'$ runs over odd prime divisors of $n$. For each such $p$ put $t=v_p-x_p$. Among terms with odd composite label divisible by $p$, let $h_p$ count all terms and $u_p$ those labelled by powers of $p$. Let $c_2$ be the sum in \eqref{eq:wp} at $p=2$. By \eqref{eq:wpr},
\[
 h_p\le\min\{t,\textstyle\sum'_r\lfloor t/r\rfloor\},\qquad
 u_p\le\min\{h_p,\lfloor t/p\rfloor\},\qquad
 2c_2\ge\textstyle\sum'_p(x_p-3)_+ .
\]
Every odd composite label contributes at least twice to $\sum'_p(h_p+u_p)$. Thus, with $F_p=x_p+\min\{x_p,3\}+h_p+u_p$,
\begin{equation}\label{eq:Fp}
 w+(w\bmod2)+2(v_2-w_2-c_2)=2(w-w_2)-2c_2\le\sum'_p F_p .
\end{equation}
Let $\rho$ be the sum of the reciprocals of the first $k-1$ odd primes. As $\rho\le886/1155$, only $p=3$ can give $\rho+1/p>1$. Hence
\[
\begin{aligned}
 F_p&\le\min\{2w_p,v_p+3+(\rho+1/p-1)_+v_p\},\\
 w&\le\bigl(\rho+(\rho-2/3)_+/3\bigr)w+3(k-1)\le2774w/3465+12 .
\end{aligned}
\]
Thus $w\le60$. For $k=3$, $w\le8w/15+6$ gives $w\le12$, and $F_p\le v_p+\min\{v_p,3\}$ gives $w+(w\bmod2)\le7+4$, so $w\le10$.

We claim $w_p<v_p$ for $p\mid n$, $p\le q$, where
\[
\begin{array}{c|ccc}
 k&3&4&5\\ \hline
 q&2&3&7\\
 n\ge&30&210&2310\\
 w\le&10&60&60
\end{array}
\]
Otherwise $3(a-1)-v_p$ disjoint blocks of $T$ and the $w_p$ fixed terms give an extremal sequence over $pG$. By minimality its three multiplicities are $a-1>p$, so the exchange argument preceding Lemma~\ref{lem:classes} fixes the same three values for all families. With $c=p^2-1$ we have $T_{pG}=1$ and $|T|-(p+1)c>2(n-p)$. Lemma~\ref{lem:classes} gives three elements with
\[
 \sum_i(n-1-\mathsf v_{g_i}(T))
 \le w+3+(p+1)(c-3)<n/2,
\]
contrary to Lemma~\ref{lem:completion}. Also $w_2+c_2<v_2$, since equality would give an extremal sequence in $2G$ containing a block sum of order at most $n/(2d)$ for some odd $d>1$.

Thus \eqref{eq:Fp} gives $w+(w\bmod2)+2\le\sum'_p F_p$. For $k=3$ this gives $w+2\le16w/15$, contradicting $w\le10$. For $p\ge5$, $\rho+1/p<1$, and $t\ge1$ if $p\le q$. Thus
\begin{equation}\label{eq:Fp2}
 F_p\le\min\{2v_p,v_p+3\},\qquad F_p\le\min\{2v_p-2,v_p+2\}\quad(p\le q).
\end{equation}
Write $p_1<p_2<\cdots$ for the odd prime divisors of $n$. If $w>40$ and $k=5$, then
$F_{p_2}\le w/5+2$, $F_{p_3}\le w/7+2$ by $w/11+3\le w/7+2$. Thus for $k=4,5$ we have $w+2\le2774w/3465+10$, whence $w\le40$.

We have $F_{p_1}\le\lfloor w/3\rfloor+2$. For $p_1\ge5$ use $\min\{2w/5,w/5+3\}\le w/3+2$. For $p_1=3$ we have $1\le t\le13$ and
\[
 h_3+u_3\le2\lfloor t/3\rfloor+\lfloor t/5\rfloor+\lfloor t/7\rfloor+\lfloor t/11\rfloor
 \le106t/105-1/7+\lfloor t/11\rfloor<t+\lfloor t/11\rfloor .
\]
Indeed at least one of $3,5,7$ does not divide $t$, and $x_3\le2$ if $t\ge11$.

For $k=4$, $w+2\le(1/3+1/5+1/7)w+8$ gives $w\le18$. Now
\[
 w+(w\bmod2)\le w/3+2\lfloor w/5\rfloor+2\lfloor w/7\rfloor\le w+2w/105 .
\]
Since $2w/105<2/5$, $w$ is even and $5\mid w$. Thus $w=10$, but the last floor loses $6/7$.

For $k=5$ and $w<14$, \eqref{eq:Fp2} gives $F_{p_i}\le2$ for $i\ge2$. Hence $w\le w/3+6$, so $w\le9$, $F_{p_i}=0$ for $i\ge2$, a contradiction. For $14\le w\le40$,
\[
 F_{p_2}\le\lfloor w/5\rfloor+2,\quad F_{p_3}\le2\lfloor w/7\rfloor-2,\quad F_{p_4}\le2\lfloor w/11\rfloor
\]
by \eqref{eq:Fp2}, $2w/11\le w/5+2$ and $\lfloor w/11\rfloor<\lfloor w/7\rfloor$ (directly for $14\le w\le19$).
Consequently
\[
 w\le\lfloor w/3\rfloor+\lfloor w/5\rfloor+2\lfloor w/7\rfloor+2\lfloor w/11\rfloor\le w+w/1155 .
\]
As $40/1155<1/11$, all four quotients are integers, contrary to $0<w\le40$.
\end{proof}

\begin{proof}[Proof of Theorem~\ref{thm:direct}]
For $k\le6$ the assertions follow from Theorem~\ref{thm:square}, Corollary~\ref{cor:reduce} and Propositions~\ref{prop:k2}, \ref{prop:m23}, with $m=1$ covered by \cite{LK89}. Propositions~\ref{prop:seven} and \ref{prop:four} give $P(m,k)$ for $k\in\{7,8,9,10,12\}$.

For $k=11$ or $k\ge13$, use induction on $km^2$. Let $m\ge2$ and let $S$ over $G=C_m\oplus C_{km}$ have no tiny zero-sum subsequence and $|S|\ge\eta(G)-1$. By Proposition~\ref{prop:select} applied to any $\eta(G)-1$ terms, there exists $F\mid S$ with
\[
 |F|=L,\qquad \mathsf w(F)\le km,\qquad
 \sum_{\ord(\bar g)=m}\mathsf v_g(F)\ge H_* .
\]
Theorem~\ref{thm:crit} gives $|S|=\eta(G)-1$ and \eqref{eq:product}. Hence $\mathsf t(G)\le\eta(G)$, proving the assertion.
\end{proof}

\begin{proof}[Proof of Theorem~\ref{thm:inverse}]
Suppose $S$ has no tiny zero-sum subsequence. The multiplicity assumption gives \eqref{eq:product} with $V=V_0=g^{\lfloor(n-1)/2\rfloor}$. In the cases without this assumption, \eqref{eq:product} follows from Propositions~\ref{cor:k7pp}, \ref{prop:seven} and the preceding proof. Corollary~\ref{cor:large} gives the asserted multiplicity.

In Lemma~\ref{lem:equality} put $f=u$ and $v=-xf-yke$. Since $\langle e\rangle\cap G[m]=\langle ke\rangle$, $(f,e)$ is a basis of $G$. In the basis $(f,-ke)$ of $G[m]$, the coordinates of $f,-ke,v$ are $(1,0),(0,1),(-x,y)$. Thus the basis and difference conditions give
\[
 \gcd(xy,m)=1,\qquad x\equiv-1\ \text{or}\ y\equiv1\ \text{or}\ x\equiv y\pmod m,\qquad
 \gcd(z,m)=1,\quad z=x+1-y .
\]
Replacing $W$ by $e^{n-1}$ preserves the absence of tiny zero-sum subsequences since $W$ realizes $[0,n-1]$. The resulting sequence $S'=e^{n-1}U$ has the expression in (2) with entries $t_g\in[1,k]$.

For $1\le b<m$ let $h_b,t_b\in[1,m-1]$ satisfy $h_b\equiv by$, $t_b\equiv bz\pmod m$. Then $a_b+b=h_b+t_b$, since both sides equal $m$ for $x\equiv-1$ and otherwise the summands agree up to order. By the $f$-coordinate every nonempty zero-sum subsequence of $S'$ uses $a_b$ terms of the first product and $b$ of the second. For such a choice $P$ with index sets $I,J$ put
\[
 Q=\sum_{i\in I}c_i+\sum_{j\in J}d_j,\qquad
 Q'=\sum_{i\in I}\gcd(c_i,k)+\sum_{j\in J}\gcd(d_j,k).
\]
Since $\ord(uf+te)=n/\gcd(k,t)$ for $\gcd(u,m)=1$, we have $\sigma(P)=(Q-kh_b)e$ and $\mathsf w(P)=Q'$. As $-n<Q-kh_b\le kt_b<n$, the unique completion by copies of $e$ has weight
\[
 Q'+\begin{cases}kh_b-Q,&Q\le kh_b,\\ n+kh_b-Q,&Q>kh_b.\end{cases}
\]
Thus $S'$ has no tiny zero-sum subsequence precisely when $Q-Q'<kh_b<Q$ for every choice, equivalently
\[
 U_{a_b}(\mathbf c)+U_b(\mathbf d)<kh_b,\qquad
 V_{a_b}(\mathbf c)+V_b(\mathbf d)<kt_b\qquad(1\le b<m).
\]
Taking $b=r,s$ gives the two inequalities in (2). Conversely, reduction modulo $m$ gives $b\le h_br$, $a_b\le h_ba_r$, $b\le t_bs$, $a_b\le t_ba_s$. By subadditivity of the sums of the largest entries,
\[
\begin{aligned}
 U_{a_b}(\mathbf c)+U_b(\mathbf d)&\le h_b\bigl(U_{a_r}(\mathbf c)+U_r(\mathbf d)\bigr)<kh_b,\\
 V_{a_b}(\mathbf c)+V_b(\mathbf d)&\le t_b\bigl(V_{a_s}(\mathbf c)+V_s(\mathbf d)\bigr)<kt_b .
\end{aligned}
\]
This proves both directions for $W=e^{n-1}$.

If $W\ne e^{n-1}$, then $(e+f)^{m-1}\mid U$, so $c_i=1$ for every $i$. Thus
\[
 a_s(k-1)+V_s(\mathbf d)<k,\qquad a_s=1,\quad V_s(\mathbf d)=0,\quad d_i=k\ (1\le i<m).
\]
Since $sx\equiv sz\equiv1\pmod m$, we get $y\equiv1\pmod m$. Restoring $W$ gives (1) with $j=k-q$.
Conversely, a short zero-sum subsequence of (1) would contain exactly $n$ terms from the first two powers, by projection modulo $\langle f\rangle$. The number $l$ of its terms equal to $e+f$ would satisfy
\[
 (k-j)m<l<(k+1-j)m,\qquad m\mid l,
\]
a contradiction. In particular only (2) can contain a short zero-sum subsequence.
\end{proof}

\begin{proof}[Proof of Theorem~\ref{thm:uniform}]
Induct on $m$, the case $m=1$ following from \cite{LK89}. Let $m>1$, $n=km$, $R=\omega(m)$, $\epsilon=\epsilon_m$ and $x=(R+2)^2$. Since $\lfloor x/p\rfloor\ge x/(2p-1)$ for $p\le x$,
\[
 \frac x3\sum_{p\le x}\frac{\log p}{p-1}
 \le\sum_{p\le x}\lfloor x/p\rfloor\log p\le\log(x!)\le x\log x .
\]
For $p\le x$ use $p^\epsilon-1\le\epsilon x^\epsilon\log p$ and for $p>x\ge9$ use $p/(p-1)\le10/9$. As $\epsilon\log x=1/10$,
\begin{equation}\label{eq:half}
 \sum_{p\mid m}\frac{p^\epsilon-1}{p-1}
 \le x^\epsilon\left(3\epsilon\log x+\frac{10R}{9x}\right)
 \le\exp(1/10)\left(\frac3{10}+\frac5{36}\right)<\frac12 .
\end{equation}
We have $(1+\nu_p(k))\tau(n_{p'})\le\tau(k)\tau(m_{p'})$ and $\sum_{p\mid m}\tau(m_{p'})\le m^{1-\epsilon}$. The latter is clear for $R=1$. For $R\ge2$, $m\ge6^{R/2}$ and $\epsilon<0.05$ give
\[
 \sum_{p\mid m}\tau(m_{p'})\le R\tau(m)/2\le R\sqrt m
 \le\frac{2\sqrt m\log m}{\log6}\le m^{1-\epsilon},
\]
since $2\sup_{y\ge1}y^{-0.45}\log y=2/(0.45\exp(1))<\log6$.
By \eqref{eq:rec1}, $\epsilon_{m/p}\ge\epsilon$ and induction,
\[
\begin{aligned}
 \left(1+\sum_{p\mid m}\frac1{p-1}\right)e(m,k)
 &\le3\tau(k)m^{1-\epsilon}+\sum_{p\mid m}\frac p{p-1}e(m/p,k)\\
 &\le6\tau(k)m^{1-\epsilon}\left(\frac12+\sum_{p\mid m}\frac{p^\epsilon}{p-1}\right).
\end{aligned}
\]
Now \eqref{eq:half} and $\tau(k)\le2\sqrt k$ give \eqref{eq:uniform}. With $G=C_m\oplus C_n$, $\eta(G)\ge n$ and $\omega(m)\le\log_2 n$, we obtain
\[
 0\le\frac{\mathsf t(G)}{\eta(G)}-1\le12\exp\left(-\frac{\log n}{20\log(2+\log_2 n)}\right)\longrightarrow0\qquad(n\to\infty).
 \qedhere
\]
\end{proof}

\begin{corollary}\label{cor:count}
For $X>0$, the number $N(X)$ of isomorphism classes of groups $G$ of rank two with $|G|\le X$ and $\mathsf t(G)>\eta(G)$ is less than $2.64\sqrt X$.
\end{corollary}
\begin{proof}
By Theorems~\ref{thm:square} and \ref{thm:direct}, $N(X)\le\sum_{k=2}^6\lfloor\sqrt{X/k}\rfloor<2.64\sqrt X$.
\end{proof}

It remains open whether the multiplicity hypothesis in Theorem~\ref{thm:inverse} can be omitted for all $m,k\ge2$. By Corollary~\ref{cor:large} it suffices to obtain \eqref{eq:product} in the remaining cases.

\end{document}